\documentclass[11pt,reqno]{amsart}
\usepackage[T1]{fontenc}
\usepackage{lmodern}
\usepackage{amsmath,amssymb,mathtools}
\usepackage[margin=1in]{geometry}
\usepackage{microtype}
\usepackage{xcolor}
\usepackage[hidelinks]{hyperref}
\usepackage{tikz}
\usepackage{tikz-cd}
\usetikzlibrary{arrows.meta}

\tikzset{
  subgroup/.style={font=\Large,inner sep=4pt,outer sep=1pt},
  quotient/.style={font=\small,fill=white,inner sep=2.5pt},
  normal inclusion/.style={line width=.5pt},
  general inclusion/.style={line width=.5pt,dash pattern=on 2.8pt off 2pt},
  explanation/.style={font=\small,align=center,inner sep=0pt}
}

\numberwithin{equation}{section}
\newtheorem{theorem}{Theorem}[section]
\newtheorem{maintheorem}{Theorem}

\newtheorem{proposition}[theorem]{Proposition}
\newtheorem{lemma}[theorem]{Lemma}
\newtheorem{corollary}[theorem]{Corollary}

\newtheorem*{question}{Question}
\theoremstyle{definition}
\newtheorem{definition}[theorem]{Definition}
\newtheorem{example}[theorem]{Example}
\theoremstyle{remark}
\newtheorem{remark}[theorem]{Remark}

\newcommand{\Z}{\mathbb Z}
\newcommand{\C}{\mathbb C}
\newcommand{\Q}{\mathbb Q}
\newcommand{\F}{\mathbb F}
\newcommand{\R}{\mathbb R}
\newcommand{\bbH}{\mathbb H}
\newcommand{\CP}{\mathbb {CP}}
\newcommand{\Sp}{\mathrm {Sp}}
\newcommand{\Res}{\operatorname{Res}}
\newcommand{\Ind}{\operatorname{Ind}}
\newcommand{\Ext}{\operatorname{Ext}}
\newcommand{\Inf}{\operatorname{Inf}}

\newcommand{\Indet}{\operatorname{Indet}}
\newcommand{\Sub}{\operatorname{Sub}}
\newcommand{\tr}{\operatorname{tr}}
\newcommand{\Ann}{\operatorname{Ann}}
\newcommand{\hocolim}{\operatorname*{hocolim}}
\newcommand{\sk}{\operatorname{sk}}
\newcommand{\CompIndex}{\textup{Comp-Index}}

\newcommand{\fg}{\mathfrak g}
\newcommand{\fh}{\mathfrak h}

\newcommand{\Sph}{\mathbb S}
\newcommand{\cF}{\mathcal F}
\newcommand{\cA}{\mathcal A}

\newcommand{\cI}{\mathcal I}
\newcommand{\Map}{\operatorname{Map}}
\newcommand{\End}{\operatorname{End}}
\newcommand{\Th}{\operatorname{Th}}
\newcommand{\rank}{\operatorname{rank}}
\newcommand{\Pin}{\operatorname{Pin}}
\newcommand{\Cof}{\operatorname{Cof}}

\newcommand{\id}{\operatorname{id}}
\newcommand{\im}{\operatorname{im}}
\newcommand{\ord}{\operatorname{ord}}
\newcommand{\cha}{\operatorname{char}}
\newcommand{\colim}{\operatorname*{colim}}
\newcommand{\eps}{\varepsilon}

\title{Composition index of ghost ideals for compact Lie groups}

\author{Yunze Lu}
\address{School of Mathematical Sciences, Zhejiang University, Hangzhou, China}
\email{luyunze@zju.edu.cn}

\author{Sihao Ma}
\address{Department of Mathematics, UCLA, Los Angeles, CA 90095-1555, USA}
\email{masihao@math.ucla.edu}

\author{XiaoLin Danny Shi}
\address{Department of Mathematics, University of Washington, Seattle, WA 98195, USA}
\email{dannyshixl@gmail.com}

\author{Zhouli Xu}
\address{Department of Mathematics, UCLA, Los Angeles, CA 90095-1555, USA}
\email{xuzhouli@ucla.edu}

\author{Shangjie Zhang}
\address{Department of Mathematics, University of Washington, Seattle, WA 98195, USA}
\email{sjzh@uw.edu}

\date{}

\begin{document}
\begin{abstract}
The \emph{composition index} of a ghost ideal in a triangulated category is the least integer $n$ such that every composite of $n$ ghosts is zero. For a compact Lie group $G$, we study the composition index of the ghost ideal consisting of maps between finite $G$-spectra that induce zero on $ RO(H)$-graded homotopy groups for every closed subgroup $H$ of $G$.

Rationally, we prove that the composition index is exactly $\rank(G)+1$. 

Integrally, we prove that the composition index is infinite for every $G$ other than a torus; for a torus $T$, the composition index is at least $\rank(T)+1$. In particular, no positive-dimensional compact Lie group satisfies the equivariant generating hypothesis.
\end{abstract}
\maketitle

\tableofcontents

\section{Introduction}

Freyd's generating hypothesis asks whether stable homotopy groups detect null maps between finite spectra \cite{Freyd}. Later, Bohmann formulated an equivariant analog of this hypothesis for compact Lie groups in terms of integer-graded homotopy groups at every closed subgroup \cite{Bohmann}. For nontrivial finite groups, the equivariant generating hypothesis was recently disproved, even when representation-graded homotopy groups at all subgroups are taken into account \cite{MSXZ}. In fact, the authors established a stronger failure of the hypothesis by showing the existence of self-map ghosts on finite spectra with arbitrarily large nonzero powers. 

In this paper, we extend these constructions to compact Lie groups. In particular, we disprove the equivariant generating hypothesis for compact Lie groups, and more generally, determine the \emph{composition index} of the equivariant ghost ideals, both integrally and rationally.

\subsection{Ghost ideals and the composition index}\label{sec:ghost-ideals}
Throughout the paper, $G$ denotes a compact Lie group.  Unless otherwise specified, we assume that $G$ is positive-dimensional.

Following \cite{MSXZ}, we call a map $f\colon X\to Y$ between finite $G$-spectra a \emph{representation-orbit ghost} if, for any closed subgroup $H\leq G$ and any $V\in RO(H)$, the induced homomorphism
\begin{equation}\label{eq:reporbghost}
 \pi_V^H(f)\colon \pi_V^H(X)\longrightarrow\pi_V^H(Y)
\end{equation}
is zero. The \emph{ghost ideal} $\cI_G$ consists of all the \emph{representation-orbit ghosts} between finite $G$-spectra. We write $\cI_{G,\Q}$ for the corresponding ideal in finite rational $G$-spectra. In particular, a nonzero element in $\cI_G$ is a counterexample to both the representation-orbit generating hypothesis \cite{MSXZ} and Bohmann's integer-graded generating hypothesis \cite{Bohmann}.

\begin{definition}\label{def:composition-index}
Fix a family of test objects in a triangulated category, and let $\cI$ be the associated ghost ideal. The \emph{composition index} of $\cI$ is the least integer $n\geq 1$ such that $\cI^n=0$, with value $\infty$ if no such $n$ exists. Here $\cI^n$ denotes the ideal generated by composites of $n$ ghosts in $\cI$.
\end{definition}

In the context of stable module categories, Chebolu, Christensen, and Min\'a\v{c} \cite{CCM} refer to the corresponding composition index of the ghost ideal as \emph{ghost number}. 

\begin{definition}\label{def:equivariant-composition-index}
We write $\CompIndex(G)$ and $\CompIndex_{\Q}(G)$ for the composition indices of the ghost ideals $\cI_G$ and $\cI_{G,\Q}$ on finite objects in the categories $\Sp^G$ of $G$-spectra and $\Sp^G_\Q$ of rational $G$-spectra, respectively.
\end{definition}

\subsection{Main results}
\begin{maintheorem}\label{thm:intro-two}
For every positive-dimensional $G$, $\cI_G\neq 0$.
\end{maintheorem}

In particular, no positive-dimensional compact Lie group satisfies either formulation of the equivariant generating hypothesis \cite{Bohmann, MSXZ}.

Theorem~\ref{thm:intro-two} gives a nonzero ghost for each $G$. We now ask for which $n$ a composite of $n$ ghosts between finite $G$-spectra can be nonzero. As shown in \cite{MSXZ}, for each nontrivial finite group $G$, $\CompIndex(G)=\infty$. For positive-dimensional compact Lie groups, we prove the following theorem.

\begin{maintheorem}\label{thm:intro-integral}
~\begin{enumerate}
\item\label{thm:intro-long} If $G$ is not a torus, then $\CompIndex(G)=\infty$. Equivalently, $\cI_G^{n}\neq 0$ for every $n\geq 1$.
\item\label{thm:intro-torus}\label{thm:integral-torus} If $T$ is a torus of rank $r\geq 1$, then $\CompIndex(T)\geq r+1$. Equivalently, $\cI_T^{r}\neq 0$.
\end{enumerate}
\end{maintheorem}

\begin{question}
    Given a torus $T$ of rank $r$, what is $\CompIndex(T)$?
\end{question}



If $\CompIndex(T)$ turns out to be finite for some $T$, then Proposition~\ref{prop:block-induction} would immediately imply that the composition index of the ghost ideal of the \emph{classical} stable homotopy category is also finite.

Rationally, we can determine the exact composition index for all compact Lie groups. For tori, the rational composition index agrees with the lower bound in Theorem~\ref{thm:intro-torus}. More generally, the rational composition index depends only on the rank.

\begin{maintheorem}\label{thm:intro-rational}
For every compact Lie group $G$ of rank $r$, the rational composition index is
\[
 \CompIndex_{\Q}(G)=r+1.
\]
\end{maintheorem}

Equivalently, $\cI_{G,\Q}^{r+1}=0$ and, for $r>0$, $\cI_{G,\Q}^{r}\neq 0$. In all previously known examples, the composition index of the ghost ideal is either $1$ or $\infty$ \cite{MX, MSXZ}. To our knowledge, Theorem~\ref{thm:intro-rational} provides the first examples of ghost ideals of topological categories with a finite composition index greater than $1$.

For finite groups, $\cI_{G,\Q}=0$ follows from the splitting theorem for rational $G$-spectra of Greenlees--May \cite[Appendix A]{GM}. For $G=S^1$, Bohmann's integer-graded counterexample gives a nonzero rational ghost $f$ with $f^2=0$ \cite{Bohmann}. By Theorem~\ref{thm:intro-rational}, $\cI_{S^1,\Q}^{2}=0$, so every composite of two rational representation-orbit ghosts is zero. For a torus $T$ of rank $r$, Greenlees has constructed an algebraic model for rational $T$-spectra whose underlying abelian category has injective dimension $r$ \cite{GreenleesTorusI, GreenleesTorusII}. Theorem~\ref{thm:intro-rational} shows that the horizontal vanishing line given by the injective dimension bound coincides with the composition index for $T$.

\subsection{Proof strategy and organization}
We first prove some general properties of representation-orbit ghosts in Section~\ref{sec:propertyofghost}. Specifically, we show that they are preserved under restriction, categorical fixed points, and geometric fixed points. They induce trivial maps on rational Borel cohomology. We also prove a generalization of the induction principle of \cite[Theorem~4.1]{MSXZ} for compact Lie groups.

In Section~\ref{sec:prelim}, we identify the endomorphism ring of the free spectrum $G_+$, and for connected $G$ of dimension $m$, study the distinguished class $u\in \pi_{m}G_+$ obtained from the framed fundamental class of $G$. Some key facts are that $u$ witnesses the splitting of the top cell of $G$, and
\[u^2=(-1)^{m+1}[G]\cdot u\]
where $[G]\in \pi_{m}S^0$ is the fundamental class of $G$ under the Pontryagin--Thom isomorphism. In particular, $u$ itself has infinite order, while $u^2$ is torsion since $[G]$ is torsion.

Using these properties of $u$, in Section~\ref{sec:compact-two} we construct a nonzero ghost of infinite order on the two-cell complex $\Cof(u)$. To prove that it is a ghost, we first show that its induced map on $H\Z$-homology is trivial by analyzing the corresponding chain map. Then using an Atiyah--Hirzebruch--type argument, we can show that a suitable integer multiple of the map must induce trivial maps on homotopy groups. Induction from the identity component then proves Theorem~\ref{thm:intro-two} for disconnected groups.

In Section~\ref{sec:long}, we prove Theorem~\ref{thm:intro-long}. In \cite{MSXZ}, ghost endomorphisms of finite $C_p$-spectra with arbitrarily long nonzero composites are constructed. It is tempting to induce these examples directly to the ambient compact Lie group. However, direct induction could produce trivial maps. To get around it, we therefore construct several finite subgroups $T_{pq}\trianglelefteq G_{pq}\leq G$, with $G_{pq}/T_{pq}\cong C_p$, such that the $T_{pq}$-geometric fixed points of a $G_{pq}$-map can be recovered from its induction to $G$: \[
\Phi^{T_{pq}}f\neq 0 \quad\Longrightarrow\quad \Ind_{G_{pq}}^G(f)\neq 0.\]
To construct such $G_{pq}$-maps, we use a subgroup $T_q\leq G_{pq}$ and show that geometric $T_q$-fixed points identify a Dress idempotent summand of $G_{pq}$-spectra with $G_{pq}/T_q$-spectra $p$-locally: 
\begin{equation*}
   \Phi^{T_q}:e_q\,\Sp^{G_{pq}}_{(p)}\xrightarrow{\ \simeq\ }\Sp^{G_{pq}/T_q}_{(p)}  
\end{equation*} We use inflation and the inverse equivalence to produce a $G_{pq}$-ghost whose geometric $T_{pq}$-fixed points recover the original $C_p$-inputs. Using the generalized induction principle, we can induce these $G_{pq}$-ghosts to nonzero $G$-ghosts.

In Section~\ref{sec:integral-torus}, we prove Theorem~\ref{thm:intro-torus} by constructing $r$ ghosts whose composite is nonzero. We first use the $S^1$-action on the odd-dimensional spheres to construct $r$ maps which induce zero maps on $H\F_2$-homology after taking representation-orbit fixed points. Then we modify them to be representation-orbit ghosts by smashing them with a finite skeleton of $H\F_2$. In fact, their composite is nonzero even after smashing with the whole spectrum $H\F_2$, which is detected by the $H\F_2\wedge T_+$-module trace.

In Section~\ref{sec:rational}, we prove Theorem~\ref{thm:intro-rational}. For the upper bound, we use Greenlees's rational model for tori \cite{GreenleesTorusI,GreenleesTorusII}: if $T$ is a torus, there is a homology functor
    \[
 \pi_*^{\cA(T)}\colon\Sp^T_{\Q}\longrightarrow\cA(T)
\]
and a strongly convergent Adams spectral sequence
\[
    E_2^{s,t}=\Ext_{\cA(T)}^{s,t}
 \bigl(\pi_*^{\cA(T)}(X),\pi_*^{\cA(T)}(Y)\bigr)
 \Longrightarrow [\Sigma^{t-s}X,Y]^T.
\]
We prove that the dual of a ghost has trivial image under $\pi_*^{\cA(T)}$, thus having Adams filtration at least $1$. Since the injective dimension of $\cA(T)$ is $r$, this gives the upper bound for tori, which can be extended to all compact abelian Lie groups. For a general compact Lie group $G$, inspired by the recent work of Greenlees \cite{GreenleesFiniteWeylBlocks}, we show that a map $f$ of finite rational $G$-spectra is null if for each closed subgroup $L\leq G$ with finite Weyl group,
\[\Phi^{\overline{[L, L]}}\Res^G_L(f)=0 \in \Sp^{L/ \overline{[L, L]}}_\Q.\]
Then the upper bound follows from the upper bound for the abelian groups $L/ \overline{[L, L]}$. For the lower bound, the construction for tori follows similarly to Section~\ref{sec:integral-torus}. We then use techniques similar to Section~\ref{sec:long} to transport the examples of tori to general $G$. We remark that if Greenlees' conjecture for the rational model for general compact Lie group $G$ were true \cite{GreenleesTriangulated}, then Theorem~\ref{thm:intro-rational} would have a uniform proof for all $G$.

\subsection*{Acknowledgments}
The fourth author thanks John Rognes for a discussion of Proposition~\ref{prop:composition-ring}. The third author is partially supported by NSF grant \mbox{DMS-2404828} and NSF CAREER grant \mbox{DMS-2541934}. The fourth author is partially supported by the AMS Centennial Research Fellowship and NSF grant \mbox{DMS-2506247}. The fifth author gratefully acknowledges that this research is supported in part by the Pacific Institute for the Mathematical Sciences.

\section{Equivariant preliminaries}\label{sec:propertyofghost}

Throughout the paper, let $G$ be a compact Lie group with identity component $G^\circ$. We write $\dim G$ for its dimension as a manifold and $\rank(G)$ for the dimension of a maximal torus of $G^\circ$. We write $H\leq G$ for a closed subgroup, $(H)$ for its conjugacy class, and $W_GH=N_G(H)/H$ for the Weyl group.

Let $\Sp^G$ denote the category of genuine $G$-spectra, and $\Sp^G_{(p)}$, $\Sp^G_\Q$ for the corresponding $p$-local and rational categories, respectively.

\subsection{Geometric fixed points}
Following \cite{HHR}, for any closed subgroup $H\leq G$, consider the family of subgroups of $N_G(H)$
\[\cF[H]:=\{K\leq N_G(H)\mid H\nleq K\}.\]
Let $E\cF[H]$ be its universal $N_G(H)$-space, and let $\widetilde{E}\cF[H]$ be the cofiber of the map $E\cF[H]_+ \to S^0$. The $H$-geometric fixed point functor is
\begin{align*}
    \Phi^H: \Sp^G &\to \Sp^{W_GH}\\
    X &\mapsto (\widetilde{E}\cF[H] \wedge \Res^G_{N_G(H)}X)^H.
\end{align*}
The following proposition follows from \cite[Theorem~VI.5.3]{MM}.

\begin{proposition}\label{prop:equivofcat}
    If $H\leq G$ is a normal subgroup, then there is an equivalence of categories
    \[\Phi^H: \{X\in \Sp^G\mid \Phi^K(X)\simeq_e 0 \text{ if } H\nleq K\} \xrightarrow{\simeq} \Sp^{G/H},\]
    where $\simeq_e$ denotes underlying equivalence.
    The inverse equivalence is given by the functor
    \[\widetilde{E}\cF[H]\wedge \Inf^G_{G/H}: \Sp^{G/H} \to \Sp^G,\]
    where $\Inf_{G/H}^G$ is inflation along $G\to G/H$.
\end{proposition}

The equivalence in Proposition~\ref{prop:equivofcat} also holds after $p$-localization or rationalization \cite[\S4.A]{GreenleesBalmer}.

\subsection{Properties of representation-orbit ghosts}

Recall from \eqref{eq:reporbghost} that a map $f: X\to Y$ of $G$-spectra is a representation-orbit ghost if $\pi_V^H(f)=0$ for any $H\leq G$, $V\in RO(H)$. Unless otherwise specified, \emph{ghost} means representation-orbit ghost. As in \cite{MSXZ}, we consider a stronger condition:
\begin{equation}\label{eq:twisted-null}
 (S^{-V}\wedge\Res_H^G f)^H=0
\end{equation}
for any $H\leq G$, $V\in RO(H)$. Write $\Map_G(X,Y)$ for the ordinary spectrum of $G$-stable equivariant maps from $X$ to $Y$. Then \eqref{eq:twisted-null} is equivalent to 
\[\Map_G(G_+\wedge_HS^V,f)=0.\] In particular, \eqref{eq:twisted-null} implies $f$ is a representation-orbit ghost. Many of the ghosts we construct in later sections will actually satisfy \eqref{eq:twisted-null}.

We present several general properties of representation-orbit ghosts.

\begin{proposition}\label{prop:geometric-colimit}
Let $G$ be a compact Lie group, and let $f\colon X\to Y$ be a representation-orbit ghost between $G$-spectra. For any closed subgroup $H\leq G$,
\begin{enumerate}
    \item $\Res_H^G f$ is an $H$-equivariant representation-orbit ghost;
    \item $f^H$, the map on categorical fixed points, is a $W_GH$-equivariant representation-orbit ghost;
    \item $\Phi^H f$ is a $W_G H$-equivariant representation-orbit ghost.
\end{enumerate}
\end{proposition}
\begin{proof}
(1) and (2) follow immediately from the definition. For part (3), since restriction preserves ghosts, it suffices to assume that $H$ is normal in $G$.

Consider any closed subgroup $K/H\leq G/H$ and any $V\in RO(K/H)$. Let $\cF_K[H]:=\{L\leq K\mid H\nleq L\}$. In particular, for any $K$-spectrum $Z$,
\[\Phi^H Z=(\widetilde{E}\cF_K[H] \wedge Z)^H.\]
Since restriction commutes with geometric fixed points, by \cite[Proposition~V.4.17]{MM} and the inflation--fixed-point adjunction, we have an identification
    \begin{align*}
        \pi_V^{K/H}(\Phi^H X) &=[S^V,\Res_{K/H}^{G/H}\Phi^H X]^{K/H}\\
        &\cong [S^V, \Phi^H(\Res^G_K X)]^{K/H}\\
        &\cong [S^V,(\widetilde{E}\cF_K[H]\wedge \Res^G_K X)^H]^{K/H}\\
        &\cong [S^{\Inf_{K/H}^K V},\widetilde{E}\cF_K[H]\wedge \Res^G_K X]^K.
    \end{align*}
    By \cite[Proposition~II.9.13]{LMS}, $\widetilde{E}\cF_K[H]$ can be modeled as
    \[\widetilde{E}\cF_K[H] \simeq \hocolim_{W\in\mathcal U_K,\ W^H=0} S^W\]
    where the colimit is taken over all finite-dimensional sub-representations $W$ of a complete $K$-universe $\mathcal U_K$ with $W^H=0$. It follows that
    \begin{align*}
        \pi_V^{K/H}(\Phi^H X) &= \colim_{W^H=0}[S^{\Inf_{K/H}^{K}V}, S^W\wedge \Res^G_K X]^K\\
        &=\colim_{W^H=0} \pi^K_{\Inf_{K/H}^K V -W}(X).
    \end{align*}
    Thus, if $f$ is a ghost, the map it induces on all groups on the right is zero. Therefore, $\Phi^H f$ must also be a representation-orbit ghost for $G/H$.
\end{proof}

The next lemma and proposition concern the behavior of representation-orbit ghosts on homotopy orbits.

\begin{lemma}\label{lem:integralhG}
Let $G$ be a compact Lie group with adjoint representation $\mathfrak g$, and let $f\colon X\to Y$ be a representation-orbit ghost between finite $G$-spectra. If $U$ is a $G$-representation such that $S^U\wedge Y$ is a retract of a suspension $G$-spectrum, then
\[
 \pi_k\bigl((S^{U\oplus\mathfrak g}\wedge f)_{hG}\bigr)=0
\]
for any $k\in \Z$.
\end{lemma}
\begin{proof}
For any based $G$-CW complex $A$, the tom Dieck splitting \cite[V.9.1]{LMS} gives
\[
\bigoplus_{(H)\leq G} \pi_k^{W_GH}\left( EW_GH_+\wedge\Sigma^\infty A^H \right) \xrightarrow{\ \cong\ } \pi_k^G(\Sigma^\infty A),
\]
where $W_GH=N_G(H)/H$. In particular, the collapse map
\[
 c_A:\pi_k^G(EG_+\wedge\Sigma^\infty A)
 \longrightarrow \pi_k^G(\Sigma^\infty A)
\]
is the inclusion of the summand of the trivial subgroup $\{e\}$. Therefore, $c_A$ is injective, and the same collapse map is also injective on any retract of $\Sigma^\infty A$. Therefore by assumption, the collapse map
\[
 c_Y\colon EG_+\wedge S^U\wedge Y\longrightarrow S^U\wedge Y
\]
induces an injection on $\pi_k^G$ for every integer $k$. Consider the commutative square
\[
\begin{tikzcd}[column sep=large, row sep=large]
 \pi_k^G(EG_+\wedge S^U\wedge X)
 \arrow[r, "f_*"]
 \arrow[d, "{(c_X)_*}"']
 &
 \pi_k^G(EG_+\wedge S^U\wedge Y)
 \arrow[d, hook, "{(c_Y)_*}"]
 \\
 \pi_{k-U}^G(X)
 \arrow[r, "{f_*}"']
 &
 \pi_{k-U}^G(Y).
\end{tikzcd}
\]
Since $f$ is a representation-orbit ghost, the bottom homomorphism is null. Since the right vertical map is injective, the top arrow must be null.

By the Adams isomorphism \cite[Theorem~2.2]{MayWirth}, for $Z=X$ or $Y$,
\[
 \pi_k^G(EG_+\wedge S^U\wedge Z)\cong \pi_k\bigl((S^{U\oplus\fg}\wedge Z)_{hG}\bigr).
\]
The claim then follows.
\end{proof}

The same conclusion of Lemma~\ref{lem:integralhG} holds for finite rational $G$-spectra as well, provided that $S^U\wedge Y$ is a retract of a rational suspension $G$-spectrum.

\begin{proposition}\label{prop:rational-borel}
Let $G$ be a compact Lie group, and let $f\colon X\to Y$ be a representation-orbit ghost between finite rational $G$-spectra. Then $f$ induces zero on rational Borel homology and cohomology:
\[H_*^G(f;\Q)=0,\qquad H_G^*(f;\Q)=0.\]
\end{proposition}
\begin{proof}
Since $Y$ is finite, there exists an actual $G$-representation $V$ and a based $G$-CW complex $A$ such that $Y$ is a retract of $S^{-V}\wedge(\Sigma^\infty A)_{\Q}$ \cite[Proposition~I.4.7 and Lemma~I.4.8]{LMS}. Let
\[U=2V+\fg.\]
Then $S^U\wedge Y$ is a retract of the rational suspension spectrum $\bigl(\Sigma^\infty(S^{V+\fg}\wedge A)\bigr)_{\Q}$. By Lemma~\ref{lem:integralhG}, the induced map
\[f_*: \pi_k\bigl((S^{U+\fg}\wedge X)_{hG}\bigr)\to \pi_k\bigl((S^{U+\fg}\wedge Y)_{hG}\bigr)\]
is trivial.

Write $d=\dim_{\R}(U+\fg)$. We choose $U+\fg$ since it is guaranteed to be orientable. As $\pi_*(\_)$ agrees with $H_*(\_ ; \Q)$ rationally, by the Thom isomorphism, 
\[
 \pi_k\bigl((S^{U+\fg}\wedge Z)_{hG}\bigr)\cong H_k\bigl((S^{U+\fg}\wedge Z)_{hG};\Q\bigr) \cong H_{k-d}(Z_{hG};\Q)
\]
for $Z=X$, or $Y$. Thus, $f_*$ being trivial implies $H_*^G(f;\Q)=0$. $H_G^*(f;\Q)=0$ follows immediately from the universal coefficient theorem.
\end{proof}

The following proposition generalizes the induction principle of \cite[Section~4]{MSXZ}.

\begin{proposition}\label{prop:block-induction}
Let $H$ be a closed subgroup of a compact Lie group $G$, and put $b=\dim(G/H)+1$. Let
\[X_0\xrightarrow{f_1} X_1\xrightarrow{f_2} \cdots\xrightarrow{f_b} X_b\] 
be a sequence of representation-orbit ghosts of $H$-spectra. Write $f=f_b\cdots f_1$. Then $\textup{Ind}_H^G(f)$ is a representation-orbit ghost of $G$-spectra. If each $f_j$ satisfies \eqref{eq:twisted-null}, then $\textup{Ind}_H^G(f)$ also satisfies \eqref{eq:twisted-null} for $G$.
\end{proposition}

\begin{proof}
Fix a closed subgroup $K\leq G$ and $V\in RO(K)$. Let $d=\dim(G/H)$, and give $G/H$ a finite $K$-CW structure of dimension at most $d$ by \cite{Illman}. Let $p:G\to G/H$ be the quotient map. Then for an $H$-spectrum $Y$, the skeletal filtration of $G/H$ gives rise to a natural filtration
\[T_i(Y)=\left(S^{-V}\wedge (p^{-1}(\sk_i(G/H))_+\wedge_H Y\right)^K.
\]
of the ordinary spectra $(S^{-V}\wedge\Res_K^G\Ind_H^G Y)^K$. In particular, $T_{-1}(Y)=0$ and $T_d(Y)=(S^{-V}\wedge\Res_K^G\Ind_H^G Y)^K$.

Let $Q_i(Y): \Cof(T_{i-1}(Y)\to T_i(Y))$ be the cofiber. We will analyze the splitting of $Q_i(Y)$ as a wedge sum over $i$-cells of the $K$-CW structure of $G/H$. 

Consider an $i$-cell $K/J\times D^i$ with characteristic map
\[\alpha:K/J\times D^i\rightarrow G/H.\]
Choose $g \in G$ such that $\alpha(eJ,0)=gH$. Comparing the stabilizers gives 
\[J=\text{Stab}_K(eJ)=\text{Stab}_K(gH)=K\cap gHg^{-1}.\]
Since $D^i$ contracts $J$-equivariantly to its
center 0, the pullback of $p$ over this cell is
$K\times_J(D^i\times gH)$, where $J$ acts on $gH$ through conjugation \[c_g:J\rightarrow H,\quad j\mapsto g^{-1}jg.\]
Smashing over $H$ with $Y$ and collapsing the boundary gives
$K_+\wedge_J(S^i\wedge c_g^*Y)$, which is the contribution of a single $i$-cell. Since smash product and fixed points are exact, we have
\[Q_i(Y)\simeq \left(S^{-V} \wedge \text{Cof}(p^{-1}(\sk_{i-1}(G/H))_+\wedge_H Y\rightarrow p^{-1}(\sk_i(G/H))_+\wedge_H Y)\right)^K.\]
Fixed points also preserve finite wedges. Therefore,
\[Q_i(Y)\simeq \bigvee_{i\text{-cells}}\left(S^{-V}\wedge K_+\wedge_J (S^i\wedge c_g^*Y)\right)^K.\]
By Wirthm\"uller isomorphism \cite[Theorem~1.1]{MayWirth}, we have 
\[Q_i(Y)\simeq \bigvee_{i\text{-cells}} \left(S^{i+L_J-\Res_J^K V}\wedge c_g^*Y\right)^J,\]
where $L_J=T_{eJ}(K/J)$ and each $i+L_J-\Res^K_J V\in RO(J).$

The conjugation $c_g^*:\text{Sp}^H\rightarrow \text{Sp}^J$ converts an $H$-representation ghost to a $J$-representation ghost. Then
\[[S^0,Q_i(f_j)]\cong \bigoplus_{i\text{-cells}} \left[S^0,S^{i+L_J-\Res^K_JV}\wedge c_g^* f_j\right]^J=\bigoplus_{i\text{-cells}}\pi^J_{-i-L_J+\Res^K_JV}(c_g^*f_j)=0\] for all $i$ and $j$. Hence, for any $\beta: S^0 \rightarrow T_i(X_{j-1})$, the composite $T_i(f_j)\beta$ maps to zero in $[S^0,Q_i(X_j)]$. By exactness, it lifts to $T_{i-1}(X_j)$.

Start with an arbitrary map $\beta_0: S^0\to T_d(X_0)$. Repeating this argument $b=d+1$ times, we obtain a map $\beta_b:S^0 \rightarrow T_{-1}(X_b)$ and 
\[\iota \circ \beta_b=T_d(f_b...f_1)\circ \beta_0,\]
where $\iota:T_{-1}(X_b)\rightarrow T_d(X_b)$ is the filtration map. Since $T_{-1}(X_b)=0$ and $\beta_0$ is arbitrary, we have $ [S^0,T_d(f)]=0$. Consequently,
\[\pi_V^K(\Ind_H^G f)\cong [S^0,T_d(f)]=0.\] Since $K$ and $V$ are arbitrary, we prove the assertion for representation-orbit ghosts. The proof for \eqref{eq:twisted-null} is similar by replacing $S^0$ with an appropriate fixed point-spectrum.
\end{proof}

\begin{remark}
The same argument shows that every representation-orbit ghost endomorphism $u$ of a finite $G$-spectrum $X$ is nilpotent. Indeed, $X$ is a retract of a cell spectrum $P$ built from attaching cells in $m$ steps. Then $u^m$ kills the retraction $P\rightarrow X$, and precomposition with the section $X\rightarrow P$ gives $u^m=0$.
\end{remark}

In particular, if $H\leq G$ has finite index, then $\Ind^G_H$ takes any $H$-ghost to a $G$-ghost.

\begin{proposition}\label{prop:finite-index}
Let $H\leq G$ be a closed subgroup of finite index. Then $\Ind^G_H$ is faithful.
\end{proposition}
\begin{proof}
Since $H$ has finite index, it is open in $G$ as well. The decomposition $G=H\sqcup (G\setminus H)$ then implies that $X\simeq H_+\wedge_H X$ is a natural wedge summand of $\Res_H^G\Ind_H^G X$. On this summand $\Res_H^G\Ind_H^G f$ agrees with $f$, so $\Ind_H^G$ is faithful.
\end{proof}

\section{The endomorphism ring of \texorpdfstring{$G_+$}{G+} and some distinguished classes}
\label{sec:prelim}

\subsection{The endomorphism ring of \texorpdfstring{$G_+$}{G+}}
\label{subsec:composition}
Throughout the paper, we write $G_+$ for the suspension spectrum $\Sigma^\infty_+ G$, which is a free $G$-spectrum with left $G$-action. Let $(G_+)^{\mathrm{op}}$ denote the same $G$-spectrum, with underlying multiplication
\[
 G_+\wedge G_+\xrightarrow{\tau}G_+\wedge G_+\xrightarrow{\mu}G_+.
\]

For a $G$-spectrum $X$, let $\End_{\Sp^G}(X)$ denote
the ordinary mapping spectrum of $G$-equivariant self-maps of $X$. The following identification is explicitly given by Greenlees--Shipley \cite[Section~3.1]{GreenleesShipleyFree}.

\begin{proposition}\label{prop:composition-ring}
There is an equivalence of ring spectra
\begin{equation}\label{eq:EndG}
    \End_{\Sp^G}(G_+) \simeq (G_+)^{\mathrm{op}} 
\end{equation}
and hence, an isomorphism of graded rings
\[
 \bigoplus_{n\in\Z}[\Sigma^nG_+,G_+]^G\cong(\pi_*G_+)^{\mathrm{op}}.
\]
\end{proposition}

In fact, there is an isomorphism of graded rings
\[\pi_*G_+ \cong (\pi_*G_+)^{\mathrm{op}}\]
induced by the group inversion map. For homogeneous $a,b$, the product on the right is
    \[a\cdot_{\mathrm{op}}b=(-1)^{|a||b|}ba.\]

The following corollaries were also obtained independently by Hedenlund--Rognes \cite[Example~5.16]{HedenlundRognes}.

\begin{corollary}
If $G$ is finite, then
\[
 \bigoplus_{n\in\Z}[\Sigma^nG_+,G_+]^G\cong(\pi_*S^0)[G]
\]
as graded rings. 
\end{corollary}

\begin{corollary}\label{cor:degree-zero}
For every compact Lie group $G$,
\[
 [\Sigma^nG_+,G_+]^G=\begin{cases}
     0\quad &\mathrm{if}\ n<0,\\
     \Z[\pi_0G] &\mathrm{if}\ n=0.
 \end{cases}
\]
\end{corollary}

\subsection{Some distinguished classes}
\label{subsec:top-cell}
Let $G$ be a connected compact Lie group of dimension $m>0$, and choose an ordered basis of $\fg=T_eG$ and let $L$ be the left-invariant framing determined by the trivialization
\[
 TG\xrightarrow{\cong}G\times\fg,
 \qquad
 v_g\longmapsto (g,(dL_{g^{-1}})(v_g) ),
\]
where $L_{g^{-1}}$ denotes left translation by $g^{-1}$.

We consider the following distinguished classes of maps. Let 
\[\iota\colon S^0\to G_+\] 
denote the nonequivariant unit map induced by the inclusion $\{e\}\hookrightarrow G$, and let 
\[\eps\colon G_+\to S^0\]
denote the augmentation induced by the projection $G\to\{e\}$. Note that since $S^0$ has a trivial $G$-action, $\eps$ is a $G$-equivariant map. By \cite{MayWirth}, there is a nonequivariant splitting 
\begin{equation}\label{eq:bottomsplittingofG+}
    \eps\iota=\id_{S^0}.
\end{equation} 

Consider the Pontryagin--Thom class of $G$, denoted by $\alpha_G \in [S^m, G_+]^G$. Explicitly, we embed the space $G$ into some large $G$-representation $V$ and consider the Pontryagin--Thom collapse map to the tubular neighborhood of $G$. This gives a $G$-equivariant stable map
\[\alpha_G: S^V \to \Th(\nu_G)\]
where $\Th(\nu_G)$ denotes the Thom spectrum of the normal bundle $\nu_G$. Note that $\nu_G=V-\tau_G$, where $\tau_G$ is the tangent bundle of $G$, trivialized by $L$. Therefore, we have an identification $\Th(\nu_G)=S^V\wedge S^{-m}\wedge G_+$, so that $\alpha_G\in [S^m, G_+]^G$. 

Let $D_G$ denote the $G$-equivariant Spanier--Whitehead duality functor. By the equivariant Atiyah duality on $L$ \cite[equation~(1.3) and Section 4]{MayWirth}, there is a $G$-equivalence
\[
 D_G(G_+)\xrightarrow{\simeq}\Sigma^{-m}G_+,
\]
such that 
\[D_G(\eps)=\Sigma^{-m} \alpha_G.\]
In particular, the nonequivariant splitting of the bottom cell of $G_+$ in \eqref{eq:bottomsplittingofG+} implies a splitting of the top cell, witnessed by
\[\Sigma^mD(\iota)\circ \Res^G_e(\alpha_G)=\id_{S^m}.\]
In summary, we have a nonequivariant identification
\begin{equation}\label{eq:G+spliting}
    G_+ \simeq S^0 \vee \sk_{m-1}(\Sigma^\infty G)\vee S^m,
\end{equation}
where $\sk_{m-1}(\Sigma^\infty G)$ is the $(m-1)$-skeleton of $\Sigma^\infty G$.

Let $[G] \in [S^m, S^0]^G$ denote the composite
\[[G]:=\eps \alpha_G,\]
whose restriction to $\pi_m S^0$ corresponds to the framed cobordism class given by $L$ on $G$. If the context is clear, we abuse notation by denoting $\eps, \alpha_G$, and $[G]$ for their corresponding restrictions as well.

Define a nonequivariant map $u\in \pi_m G_+$ by
\begin{equation}\label{eq:defofu}
    u:=\alpha_G-\iota([G]).
\end{equation}

\begin{proposition}\label{prop:top-cell}
The map $u$ satisfies
\[\Sigma^mD(\iota)\circ u=\id_{S^m}, \qquad \eps u=0.\]
Consequently, $u$ has infinite additive order.
\end{proposition}
\begin{proof}
    Since the composite $S^0\xrightarrow{\iota} G_+ \xrightarrow{\Sigma^m D(\iota)} S^m \in \pi_{-m}S^0$ must be trivial,
    \begin{align*}
    \Sigma^mD(\iota)\circ u&=\Sigma^mD(\iota)\circ \alpha_G-\Sigma^mD(\iota)\circ \iota[G]\\
    &=\id_{S^m}
    \end{align*}
    This forces $u$ to have infinite additive order. Moreover,
    \[\eps u=\eps\alpha_G-\eps\iota([G])=[G]-[G]=0.\]
\end{proof}

In other words, $u$ is a section of the top cell of $G_+$, while the component to the bottom cell in \eqref{eq:G+spliting} is null. In particular, it factors as
\[S^m\xrightarrow{\alpha_G} G_+ \longrightarrow \Sigma^\infty G\longrightarrow G_+,\]
where the latter two maps are given by the bottom cell splitting \eqref{eq:G+spliting}.

\begin{proposition}\label{prop:top-product}
For any $x\in\pi_kG_+$ with $k\geq0$, $x \alpha_G=(\eps x)\cdot \alpha_G$. Consequently
\begin{equation}\label{eq:top-product}
 \alpha_G^2=[G] \cdot \alpha_G,\qquad u \alpha_G=0,\qquad
 u^2=(-1)^{m+1}[G]\cdot  u.
\end{equation}
\end{proposition}
\begin{proof}
Since $\alpha_G$ is a $G$-equivariant map, the square in the following diagram commutes
\[
 \begin{tikzcd}
S^{k}\wedge S^m \arrow[rd, "x\wedge \id_{S^m}"] &                                                                                             &                                      \\
                                                  & G_+\wedge S^m \arrow[r, "\eps \wedge \id_{S^m}"] \arrow[d, "\id_{G_+}\wedge \alpha_G"'] & S^m \arrow[d, "\alpha_G"] \\
                                                  & G_+ \wedge G_+ \arrow[r, "\mu"']                                                            & G_+,                                 
\end{tikzcd}
\]
where $\mu$ denotes the multiplication of $G$. Therefore, precomposing with $x$, we have 
\[x \alpha_G = (\eps x) \cdot \alpha_G.\]

Taking $x=\alpha_G$ gives $\alpha_G^2=[G] \cdot \alpha_G$ and taking $x=u$ gives $u \alpha_G=0$. Since $\alpha_G=u+\iota([G])$, by graded-commutativity,
\[
  0=u\alpha_G=u^2+u\iota([G])=u^2+(-1)^m\iota([G])u,
\]
which gives the last equality.
\end{proof}

By Proposition~\ref{prop:composition-ring}, we also write
$u$ for the corresponding $G$-equivariant map $\Sigma^mG_+\to G_+$.

\begin{example}\label{ex:twocellS1}
For $G=S^1$, we have the splitting $(S^1)_+\simeq S^0\vee S^1$. In this case, the augmentation ideal $\ker(\eps)$ is generated by $u$ in degree one, and
\[
 u^2=\eta u,\qquad [S^1]=\eta,\qquad \alpha_{S^1}=u+\iota(\eta),
\]
where $\eta$ is the generator of $\pi_1S^0\cong\Z/2$ 
\cite[Proposition~3.3]{HedenlundRognes}.
\end{example}

\begin{example}
For $G=SU(2)\cong Sp(1)\cong S^3$, similarly
$G_+\simeq S^0\vee S^3$, and the augmentation ideal $\ker(\eps)$ is generated by $u$ in degree three. By \cite[Proposition~3.4]{HedenlundRognes}, we have 
\[u^2=\nu u, \qquad [SU(2)]=\nu,  \qquad \alpha_{SU(2)}=u+\iota(\nu)\] 
for some generator $\nu\in\pi_3 S^0\cong\Z/24$.
\end{example}

\begin{example}
For $G=SO(3)\simeq \R P^3$, $G_+\simeq S^0\vee \Sigma^\infty \R P^2 \vee S^3$. By \cite{Minami}, 
\[u^2=2\nu u, \qquad [SO(3)]=2\nu,\qquad  \alpha_{SO(3)}=u+\iota(2\nu).\]
In particular, $u^2$ has order 12 in this case.
\end{example}

In all these examples, the classes $u$ have infinite additive order. They will be the attaching maps used for the construction in Section~\ref{sec:compact-two}.

\begin{remark}
    Note that the class $\alpha_G$ and $u$ can be similarly defined for disconnected compact Lie groups. In particular, when $G=C_p$, the cyclic group of order $p$, the fundamental class $[G]$ corresponds to
    \[[G]=\eps \alpha_G=[C_p/e]: S^0 \to {C_p}_+\to S^0,\]
    and the equivariant lift of $u: {C_p}_+ \to {C_p}_+$ corresponds to $[C_p/e]-p$.
\end{remark}

\subsection{Secondary relations in $\pi_*G_+$}\label{sec:toda}
In this subsection, we present some examples of higher-order relations in $\pi_*(G_+)$ that may be of independent interest.

\begin{proposition}\label{prop:c2todabracket}
    For $G=C_2=\langle g\rangle$, the Toda bracket
    \[\langle 1+g, 1-g, 1+g \rangle=\{0, \eta(1+g)\}\subseteq \pi_1S^0[C_2].\]
\end{proposition}
\begin{proof}
    Since $\pi_1S^0[C_2] = \F_2\{\eta, \eta g\}$, the indeterminacy of the bracket is $\Indet=\F_2\{\eta(1+g)\}$. Consider the induced map by $\eps$ 
    \[\eps_*: \pi_1S^0[C_2]\to \pi_1S^0.\]
    We have 
    \[\eps_*(\langle 1+g, 1-g, 1+g \rangle)=\langle 2, 0, 2 \rangle=\{0\} \subseteq \pi_1S^0,\]
    which implies \[\langle 1+g, 1-g, 1+g \rangle\subseteq  \ker(\eps_*)=\F_2\{\eta(1+g)\}=\Indet.\] 
    The claim then follows.
\end{proof}

For $G=O(2)=S^1 \rtimes C_2$, by Corollary~\ref{cor:degree-zero}, write $\pi_0 O(2)_+=\Z[C_2]=\Z\{1, g\}$. Moreover, let $u\in\pi_1O(2)_+$ denote the image of the distinguished class $u\in\pi_1(S^1)_+$ from Example~\ref{ex:twocellS1} under the inclusion of the identity component $S^1\hookrightarrow O(2)$. Then $\pi_*O(2)_+$ is a free $\pi_*S^0$-module with basis $1,g, u, ug$ with $|g|=0, |u|=1$ subject to relations $g^2=1, gu=-ug, u^2=\eta u$. In particular,
\[\pi_1 O(2)_+=\Z\{u, ug\}\oplus \F_2\{\eta, \eta g\}\]

\begin{proposition}
    For $G=O(2)$ and $g\in \pi_0 O(2)_+$ defined above, the Toda bracket
    \[\langle 1+g, 1-g, 1+g \rangle=\Z\{u(1+g), u(1-g)\}\oplus \F_2\{\eta(1+g)\}.\]
    In particular, $0\in \langle 1+g, 1-g, 1+g \rangle$.
\end{proposition}
\begin{proof}
The indeterminacy of the bracket is
\[(1+g)\cdot \pi_1 O(2)_+ +\pi_1O(2)_+\cdot (1+g)\]
which gives $\Indet=\Z\{u(1+g), u(1-g)\}\oplus \F_2\{\eta(1+g)\}$. Since the inclusion $C_2 \hookrightarrow O(2)$ takes the bracket in Proposition~\ref{prop:c2todabracket} to the bracket of the same form here, they should both contain $0$. The claim then follows.
\end{proof}

Now we consider $G=\Pin(2)=S^1\cup jS^1 \subseteq \bbH^\times$. By Corollary~\ref{cor:degree-zero}, $\pi_0 \Pin(2)_+=\Z[C_2]$, and we denote the generator of $C_2$ by $g$. (This $g$ corresponds to the component $jS^1$.) Moreover, let $u\in\pi_1 \Pin(2)_+$ denote the image of the distinguished class $u\in\pi_1(S^1)_+$ from Example~\ref{ex:twocellS1} under the inclusion $S^1\hookrightarrow \Pin(2)$. Then, $\pi_*\Pin(2)_+$ is a free $\pi_*S^0$-module with basis $1,g, u, ug$ and there is an isomorphism of graded rings
\[\pi_* O(2)_+ \cong \pi_*\Pin(2)_+.\]
However, these two rings have distinct Toda bracket structures.

\begin{proposition}
    For $G=\Pin(2)$ and $g \in \pi_0\Pin(2)_+$ defined above, the Toda bracket
    \[\langle 1+g, 1-g, 1+g \rangle \ni u\]
    with indeterminacy 
    \[\Indet=\Z\{u(1+g), u(1-g)\}\oplus \F_2\{\eta(1+g)\}.\]
    In particular, it does not contain $0$.
\end{proposition}
\begin{proof}
The indeterminacy of the bracket is
\[(1+g)\cdot \pi_1\Pin(2)_+ +\pi_1\Pin(2)_+\cdot (1+g)\]
which gives $\Indet=\Z\{u(1+g), u(1-g)\}\oplus \F_2\{\eta(1+g)\}$.

We find a particular element in the Toda bracket. Let $g$ be represented by the point $j\in\Pin(2)$. Before passing to homotopy, both products $(1+g)(1-g)$ and $(1-g)(1+g)$ are represented by the difference of the points $1$ and $j^2=-1$. The path
\[\gamma(t)=e^{\pi i t},\qquad 0\leq t\leq1,\]
from $1$ to $-1$ gives a nullhomotopy of these products. Taking these nullhomotopies in the definition of the Toda bracket, we obtain some element $\theta\in\langle1+g,1-g,1+g\rangle$.

Let $h:\pi_1\Pin(2)_+\to H_1(\Pin(2)_+;\F_2)$ be the Hurewicz map. Since $\Pin(2)$ has two disjoint copies of $S^1$, we have
\[ H_1(\Pin(2)_+;\F_2) =\F_2\{\bar u,\overline{ug}\}, \]
where $\bar u$ and $\overline{ug}$ are the fundamental classes of the two components, respectively. Define
\[
\omega:H_1(\Pin(2);\F_2)\longrightarrow\F_2
\]
by $\omega(\bar u)=\omega(\overline{ug})=1$. Thus $\omega$ records the parity of the sum of the winding numbers in the two components. We compute the Hurewicz image of $\theta$ using $\F_2$-singular chains.
Under the map $h$, both $1+g$ and $1-g$ are represented by
$[1]+[j]$ modulo $2$, where $[z]$ denotes the degree-zero singular chain of the point $z$. Since $j^2=-1$, we have
\[ ([1]+[j])^2=[1]+[-1]=\partial\gamma.\]
Thus, gluing the two nullhomotopies gives a cycle 
\[([1]+[j])\gamma+\gamma([1]+[j]) =[j]\gamma+\gamma[j].\]
Since 
\[j\gamma(t)=e^{-\pi i t}j, \qquad \gamma(t)j=e^{\pi i t}j,\]
the two paths are opposite semicircles in $jS^1$, so their sum winds once around that component. Therefore, $\omega(h(\theta))=1$. 

On the other hand, the induced map of $\eps$ gives
\[\eps(\theta)\in\langle2,0,2\rangle=\{0\}.\]
Since $\eps u=0$, the only possibility is
\[\langle1+g,1-g,1+g\rangle=u+\Indet.\]
In particular, the bracket does not contain zero.
\end{proof}

\section{An infinite-order ghost on a two-cell complex}
\label{sec:compact-two}
In this section, we show that there exists a nontrivial $G$-equivariant ghost on a two-cell complex for any positive dimensional compact Lie group $G$, thus proving Theorem~\ref{thm:intro-two}. Motivated by the two-cell example in \cite[Section~2]{MSXZ}, our construction is based on the distinguished class $u$ in Section~\ref{sec:prelim}.

\subsection{The connected case}
Suppose first that $G$ is connected with dimension $m>0$. Since $[G] \in \pi_mS^0$, which is a finite group by \cite{SerreClasses}, let $n$ be the order of $[G]$. View $u:\Sigma^m G_+ \to G_+$ as a $G$-equivariant map by Proposition~\ref{prop:composition-ring}. 
Define $X:=\Cof(u)$. Equivalently, $X$ fits into the cofiber sequence
\begin{equation}\label{eq:twocellcofibseq}
 \Sigma^mG_+\xrightarrow{u}G_+\xrightarrow{i}X
 \xrightarrow{\delta}\Sigma^{m+1}G_+.
\end{equation}
By Proposition~\ref{prop:composition-ring} and Proposition~\ref{prop:top-product}, $nu^2=(-1)^{m+1}n\cdot [G]\cdot u=0$, so we can choose a lift
\[
 \tilde{u}\colon\Sigma^{2m+1}G_+\longrightarrow X,
 \ \  \mathrm{with}\ \ \delta \tilde{u}=n\cdot \Sigma^{m+1}u.
\]
Define $f: \Sigma^m X\to X$ to be the composite
\begin{equation}\label{eq:defoff}
    f:\Sigma^mX\xrightarrow{\Sigma^m \delta} \Sigma^{2m+1}G_+ \xrightarrow{\tilde{u}} X.
\end{equation}

\begin{figure}[!htbp]
\centering
\begin{tikzpicture}[
  x=1cm,y=1cm,scale=.94,transform shape,font=\small,
  dimcell/.style={rectangle,draw,fill=white,
    minimum size=1cm,inner sep=0pt,
    font=\fontsize{8}{9}\selectfont},
  attachment/.style={line width=.5pt},
  cellmap/.style={-{Latex[length=2mm,width=1.4mm]},
    line width=.6pt,shorten <=2pt,shorten >=2pt}
]
  \node[dimcell] (s0) at (0,1.4) {$m$};
  \node[dimcell] (s1) at (0,3.6) {$2m+1$};

  \node[dimcell] (t0) at (4,0)   {$0$};
  \node[dimcell] (t1) at (4,2.2) {$m+1$};

  \draw[attachment] (s1.south) --
    node[left=1pt] {$u$} (s0.north);
  \draw[attachment] (t1.south) --
    node[right=1pt] {$u$} (t0.north);

  \draw[cellmap] (s1.east) --
    node[above=3pt] {$nu$} (t1.west);
  \draw[cellmap] (s0.east) --
    node[above=3pt] {$0$} (t0.west);

  \node[anchor=east] at (-1,1.8) {$f:$};
  \node at (0,-.9) {$\Sigma^m \Cof(u)$};
  \node at (4,-.9) {$\Cof(u)$};
\end{tikzpicture}
\caption{A cell diagram for $X=\Cof(u)$ and $f$.}
\label{fig:twocell}
\end{figure}
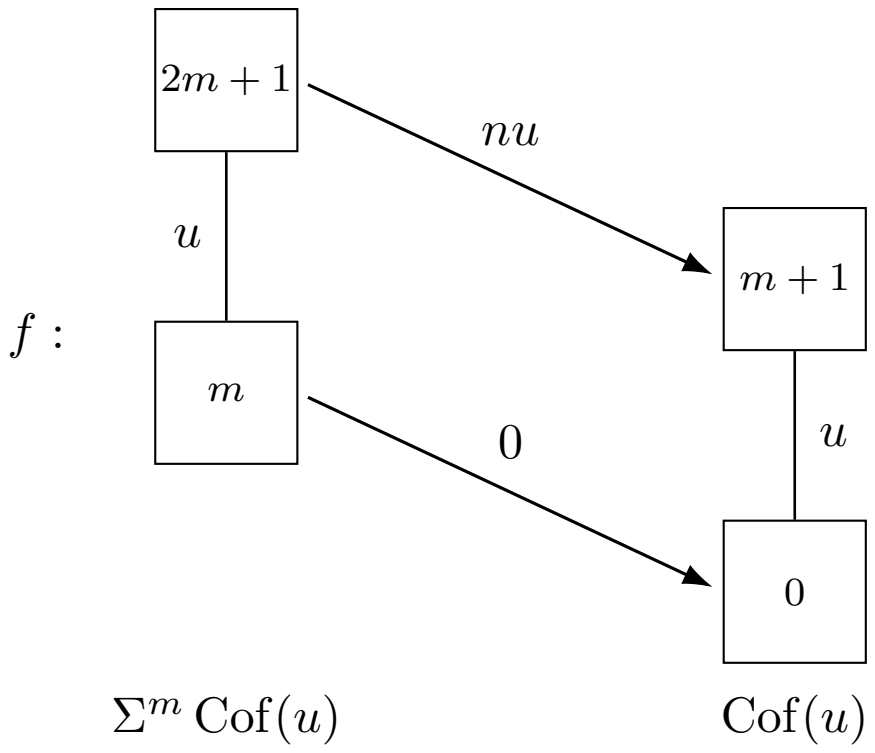

A cell diagram of $f$ is shown in Figure~\ref{fig:twocell}. As in \cite{WX, MSXZ}, each square labeled with $n$ denotes a free cell $\Sigma^n G_+$. Lines without arrows denote attaching maps, and horizontal arrows denote morphisms.

We next show that the map $f$ we constructed vanishes in $H\Z$-homology.

\begin{lemma}\label{lem:two-cell-chain}
Let $G$ be a connected compact Lie group of dimension $m>0$, and let $f\colon\Sigma^mX\to X$ be the map in \eqref{eq:defoff}. Then, for any closed subgroup $H\leq G$ and $V\in RO(H)$,
\begin{equation}\label{eq:twocell-homology-null}
 H\Z\wedge (S^{-V}\wedge\Res_H^G f)^H=0
\end{equation}
as a map of $H\Z$-module spectra.
\end{lemma}
\begin{proof}
Fix $H$ and $V$, and denote $B=(S^{-V}\wedge\Res_H^G G_+)^H$, $Y=(S^{-V}\wedge\Res_H^G X)^H.$ By the Adams isomorphism \cite[Theorem~II.7.1]{LMS}, there is an equivalence
\begin{equation}\label{eq:thom-test}
 B\simeq\Th_{H\backslash G}\bigl(G\times_H(\mathfrak h-V)\bigr),
\end{equation}
where $\fh$ is the adjoint representation of $H$ and $H\backslash G$ denotes the quotient of $G$ by left $H$-multiplication. Write 
\[b=\dim H-\dim V , \qquad w=\dim G-\dim H=m-\dim H,\]
so that $B$ has cells in dimensions between $b$ and $b+w$, while $Y$ has cells in dimensions between $b$ and $b+m+1+w$.

By the Dold--Kan correspondence $\mathcal H\colon D(\Z)\simeq\operatorname{Ho}(\operatorname{Mod}_{H\Z})$ \cite{SchwedeShipleyModules}, let $C$ be a finite chain complex of free abelian groups that satisfies
\[
 \mathcal H(C)\simeq\Sigma^{-b}(H\Z\wedge B).
\]
In particular, $C$ is concentrated in degrees between $0$ and $w$ with $w\leq m$. (We use homological grading, with $\partial_{\Sigma C}=-\partial_C$.)
Applying $(S^{-V}\wedge \Res^G_H(\_))^H$ to \eqref{eq:twocellcofibseq} and $\tilde{u}$, and smashing with $H\Z$, we obtain a triangle and a lift in $D(\Z)$:
\[
 \begin{gathered}
 \Sigma^mC\xrightarrow{u_C}C\longrightarrow Z
   \xrightarrow{\delta_C}\Sigma^{m+1}C,\\
 \tilde{u}_C\colon\Sigma^{2m+1}C\longrightarrow Z,
 \qquad \delta_C\tilde{u}_C=n\Sigma^{m+1}u_C,
 \end{gathered}
\]
where $\mathcal H(Z)\simeq\Sigma^{-b}(H\Z\wedge Y)$, and
$\mathcal H(\tilde{u}_C\Sigma^m\delta_C)$ corresponds to \eqref{eq:twocell-homology-null} after shifting by $\Sigma^{-b}$. Thus, it is enough to show that 
\[\tilde{u}_C\Sigma^m\delta_C=0.\]

If $\dim H>0$, then $w<m$, so $H_m(C)=0$. If $H$ is finite, the manifold $H\backslash G$ is connected, closed, and oriented. By the Thom isomorphism \cite[p.~283]{Spanier}, 
\[H_*(C)=H_*(H\backslash G;\mathcal L),\]
where $\mathcal L$ is the orientation local system of the virtual bundle in \eqref{eq:thom-test}. For trivial $\mathcal L$, one has $H_0(C)=H_m(C)=\Z$; otherwise, by Poincar\'e duality, $H_m(C)\cong H^0(H\backslash G;\mathcal L)=0$. Therefore, either $H_m(C)=0$ or $H_0(C)=H_m(C)=\Z$.

Now, for degree reasons, the only possible nonzero induced map of $u_C$ is at degree $m$, and similarly the only possible nonzero induced map of $\tilde{u}_C$ is at degree $2m+1$. Thus, if $H_m(C)=0$, then $H_{2m+1}(Z)=0$ and we have $\tilde{u}_C=0$, and thus, $\tilde{u}_C\Sigma^m\delta_C=0$. 

Otherwise, $\dim H=0$ and $H_0(C)=H_m(C)=\Z$. Choose $x_0 \in C_0$ representing a generator of $H_0(C)$, so that $C_0=\Z\{x_0\}\oplus\im\partial_1$. At degree $m$, choose $x_m$ generating $\ker\partial_m=H_m(C)$. This kernel is a direct summand of $C_m$, since $C_m/\ker\partial_m\cong\im\partial_m$ is free. Thus there is a decomposition of chain complexes
\begin{equation}\label{eq:chainsplitting}
    C=\Z\{x_0\}\oplus C'\oplus\Z\{x_m\}, \qquad |x_0|=0,\quad |x_m|=m. 
\end{equation}
The map $u_C$ is zero on the other summands and satisfies $u_C(\Sigma^m x_0)=c x_m$ for some $c\in\Z$. Let $y_0 \in Z_{m+1}, y_m \in Z_{2m+1}$ denote the preimages of $x_0,x_m$ in $\Sigma^{m+1}C$ under $\delta_C$. By abuse of notation, let $x_m\in Z$ denote the image of $x_m\in C$, and let $\partial$ denote the differential in $Z$. Then
\begin{equation}\label{eq:partialinz}
    \partial y_0=c x_m,\quad \partial y_m=0.
\end{equation}
Let $T$ be the complex $\Z\{y_0\}\xrightarrow{c}\Z\{x_m\}$ in degrees $m+1,m$. By the above discussion, the splitting of \eqref{eq:chainsplitting} gives a splitting of chain complexes
\begin{equation}\label{eq:chainsplittingofz}
     Z\cong\Z\{x_0\}\oplus T\oplus\Z\{y_m\} \oplus C'\oplus\Sigma^{m+1}C'.
\end{equation}
Here $\Z\{x_0\}$ and $\Z\{y_m\}$ are concentrated in degrees $0$ and $2m+1$, respectively, and the differential preserves each summand. For the map $\tilde{u}_C$, since $\delta_C\tilde{u}_C=n\Sigma^{m+1}u_C$ holds strictly for the classes at the chain level, we have $\tilde{u}_C(\Sigma^{2m+1}x_0)=nc y_m$. Consequently $\tilde{u}_C\Sigma^m\delta_C$ sends $\Sigma^m y_0$ to $nc y_m$ and is zero on all other summands.

Define $K\colon\Sigma^mZ\to Z$ by $K(\Sigma^m x_m)=(-1)^m n y_m$ and zero on all other summands.
\[
\begin{tikzcd}[column sep=2.5em,row sep=3em]
 \Sigma^mT\colon
 & 0\arrow[r]\arrow[d,"0"']
 & \Z\{\Sigma^m y_0\}\arrow[r,"(-1)^m c"]\arrow[d,"nc"']
 & \Z\{\Sigma^m x_m\}\arrow[r]\arrow[d,"0"]
       \arrow[dl,dashed,"K"]
 & 0\arrow[d,"0"] \\
 \Z\{y_m\}\colon
 & 0\arrow[r]
 & \Z\{y_m\}\arrow[r,"0"']
 & 0\arrow[r] & 0
\end{tikzcd}\]
By the splitting in \eqref{eq:chainsplittingofz}, it is enough to consider the zero summand at other irrelevant degrees. Since $\partial_{\Sigma^m Z}=(-1)^m\partial_Z$,
\[
 (\partial K+K\partial)(\Sigma^m y_0)
 =K\bigl((-1)^m c \Sigma^m x_m\bigr)
 =nc y_m=\tilde{u}_C\Sigma^m\delta_C(\Sigma^m y_0).
\]
As both sides vanish on every other summand, $\tilde{u}_C\Sigma^m\delta_C=\partial K+K\partial$ is chain nullhomotopic, which proves the claim.
\end{proof}

We need to slightly modify the map $f$ in order to upgrade the vanishing result in $\operatorname{Mod}_{H\Z}$ in Lemma~\ref{lem:two-cell-chain} to the vanishing in homotopy. For a finite group $A$, let $\ord A$ denote the order of the group $A$. 

\begin{lemma}\label{lem:HZvanishingtogeneral}
Let $Y_1, Y_2$ be nonequivariant finite spectra such that $Y_1$ has cells in degrees $\leq m$ and $Y_2$ has cells in degrees $\geq n$ for some $n\leq m$. Consider
\[N:=\prod_{j=1}^{m-n} \ord(\pi_j S^0).\]
Suppose that there is a map $s: Y_1 \to Y_2$ satisfying $H\Z \wedge s=0$. Then
\[
 N\cdot s=0.
\]
\end{lemma}
\begin{proof}
Consider the $\pi_*$-based Atiyah--Hirzebruch spectral sequence for $DY_1 \wedge Y_2$. 
\[E^1_{s, t}=\bigoplus_{\text{$t$-cells }} \pi_s(S^t)\implies \pi_s(DY_1\wedge Y_2).\]
Write
\[F_n=\im\bigl(\pi_0(DY_1\wedge Y_2)^{(n)}\longrightarrow\pi_0(DY_1\wedge Y_2)\bigr)
\]
for the induced filtration on $\pi_0 (DY_1\wedge Y_2)$, where $(DY_1\wedge Y_2)^{(n)}$ is the $n$-skeleton of $(DY_1\wedge Y_2)$. By assumption, $DY_1\wedge Y_2$ has cells in degrees $\geq n-m$, thus,
\[
 0=F_{n-m-1}\subseteq F_{n-m}\subseteq\cdots
 \subseteq F_{-1}\subseteq F_0=\pi_0(DY_1\wedge Y_2).
\]

Since $H\Z\wedge s=0$, we have $s\in F_{-1}\subset\pi_0(DY_1\wedge Y_2)$. Moreover, for $1\leq j\leq m-n$,
\[
 F_{-j}/F_{-j-1}\cong E^\infty_{0,-j},
\]
which is a subquotient of the $E^1_{0, -j}$. As $E^1_{0, -j}$ consists of a finite direct sum of copies of $\pi_jS^0$, it is annihilated by $\ord(\pi_jS^0)$. Multiplying $s$ successively by $\ord(\pi_jS^0)$, we have
\[
 \bigl(\prod_{j=1}^{m-n}\ord(\pi_jS^0)\bigr) \cdot s=N\cdot s
 \in F_{n-m-1}=0.
\]
\end{proof}

\begin{remark}
    An alternative proof for Lemma~\ref{lem:HZvanishingtogeneral} can be found in \cite[Theorem~4.1]{ArlettazHurewicz}.
\end{remark}

Write
\begin{equation}\label{eq:uniform-two-cell-multiple}
 N_m:=\prod_{j=1}^{3m+1}\ord\pi_jS^0,
\end{equation}
and define
\begin{equation}\label{eq:twocellghost}
 F:=N_m \cdot f\colon\Sigma^mX\longrightarrow X.
\end{equation}

\begin{proposition}\label{prop:two-cell-integral-tests}
Let $G$ be a connected compact Lie group of dimension $m>0$. Then $F$ defined in \eqref{eq:twocellghost} has infinite additive order and satisfies for any closed subgroup $H\leq G$ and $V\in RO(H)$
\[
 (S^{-V} \wedge \Res_H^G F)^H=0.
\] 
In particular, $F$ is a nonzero representation-orbit ghost. 
\end{proposition}
\begin{proof}
We first show that $f$ has infinite order. Suppose $kf=0$ for some nonzero integer $k$. Then $kf=k\tilde{u} \circ \Sigma^m\delta=0$. Using exactness of \eqref{eq:twocellcofibseq}, we have a factorization
\[
 k\tilde{u}=v\circ \Sigma^{m+1}u,
\]
for some $v: \Sigma^{m+1}G_+\longrightarrow X$.
By Corollary~\ref{cor:degree-zero}, $\delta \circ v \in [G_+, G_+]^G=\Z$ so there exists some $\ell \in\Z$ such that $\delta \circ v=\ell \cdot \id_{G_+}$. On the other hand, \eqref{eq:twocellcofibseq} gives $(\Sigma u)\circ \delta \circ  v=0$, so $\ell u=0$. As $u$ has infinite order, $\ell=0$. Thus,
\[0=\delta \circ v \circ \Sigma^{m+1}u=\delta \circ k \tilde{u}=kn \cdot \Sigma^{m+1}u\]
which contradicts with $u$ having infinite order. Consequently, $F=N_m f$ also has infinite order. In particular, this shows that $F$ is essential.

For any closed subgroup $H\leq G$ and $V\in RO(H)$, write
\[
 Y=(S^{-V}\wedge\Res_H^G X)^H,\qquad b=\dim H-\dim V.
\]
As in the proof of Lemma~\ref{lem:two-cell-chain}, $Y$ has cells in dimension $\geq b$ and $\Sigma^mY$ has no cells above dimension $b+3m+1$. By Lemma~\ref{lem:two-cell-chain}, the map
\[h=(S^{-V}\wedge\Res_H^G f)^H\colon\Sigma^mY\to Y\]
satisfies $H\Z\wedge h=0$. By Lemma~\ref{lem:HZvanishingtogeneral}, $N_m \cdot h=0$. As $F=N_m\cdot f$, we have
\begin{equation}\label{eq:twocell-tests-null}
 (S^{-V}\wedge\Res_H^G F)^H=0.
\end{equation}
\end{proof}

In particular, since $F$ has infinite order, $F$ is a nonzero representation-orbit ghost in the rational $G$-equivariant stable homotopy category.

We give a concrete example in the $S^1$-equivariant homotopy category based on our construction.

\begin{example}\label{ex:S1}
We explicitly spell out this two-cell example for $G=S^1$. The two-cell spectrum $X$ is defined as the cofiber of $u$ viewed as an equivariant map
\[\Sigma(S^1)_+\xrightarrow{u} (S^1)_+ \xrightarrow{i} X \xrightarrow{\delta} \Sigma^2(S^1)_+. \]
Using the nonequivariant splitting
$(\iota,u)\colon S^0\vee S^1\xrightarrow{\simeq}(S^1)_+$, the identification of Proposition~\ref{prop:composition-ring} and the relation $u^2=\eta u$ imply that the attaching map $u$ at the underlying level corresponds to
\[
\begin{pmatrix}
0&0\\
1&\eta
\end{pmatrix}
: S^1\vee S^2\longrightarrow S^0\vee S^1.
\]
In particular, \[\Res_e^{S^1}X\simeq S^0\vee S^3.\]
   
Concretely, we claim that 
\[X \simeq \Sigma^\infty_+S(\C^2),\]
where $S(\C^2)$ is the unit sphere in $\C^2$ with $S^1$ acting diagonally on $\C^2$. Note that $\Sigma^\infty_+S(\C^2)$ also has two free $S^1$-cells in dimensions $0$ and $2$. Suppose $\Sigma^\infty_+S(\C^2)$ fits into the cofiber sequence
\[
 \Sigma(S^1)_+\xrightarrow{v}(S^1)_+
 \xrightarrow{j} \Sigma^\infty_+S(\C^2)\longrightarrow\Sigma^2(S^1)_+.
\]
It is enough to show that $v= \pm u$. As the bottom cell splits, $\eps: (S^1)_+\to S^0$ factors through $\Sigma^\infty_+S(\C^2)$ as $\tilde{\eps}: \Sigma^\infty_+S(\C^2)\to S^0$, and we have
\[
 \eps v=\tilde{\eps} jv=0.
\]
By Proposition~\ref{prop:composition-ring}, $v$ corresponds to some nonequivariant class 
\[v\in \pi_1(S^1)_+=\Z/2\{\eta\}\oplus \Z\{u\}.\]
The induced map of $\eps$
\[
\eps_*:\Z/2\oplus\Z \longrightarrow\Z/2,
\]
is the projection onto the $\Z/2$ summand. Since $\eps v=0$, we have $v=ku$ for some $k\in\Z$.

Nonequivariantly, $S(\C^2)\cong S^3$, so $H_1(\Sigma^\infty_+S(\C^2);\Z)=H_2(\Sigma^\infty_+S(\C^2);\Z)=0$. The long exact sequence in homology therefore gives
\[
 0\longrightarrow H_1\bigl(\Sigma(S^1)_+;\Z\bigr) \xrightarrow{v_*} H_1\bigl((S^1)_+;\Z\bigr) \longrightarrow 0,
\]
and thus, $v$ induces an isomorphism. In fact, since both homology groups are $\Z$, the above matrix implies that $u$ also induces an isomorphism on $H_1$. Therefore, the only possibility is $k=\pm1$, so $v=\pm u$.

As $[S^1]=\eta$ has order two, $2u^2=0$. Choose an equivariant lift $\tilde{u}:\Sigma^3(S^1)_+\longrightarrow X$ with $\delta\tilde{u}=2\Sigma^2u$. Define $f=\tilde{u}\circ\Sigma\delta: \Sigma X\longrightarrow X$, and $N=\prod_{j=1}^4 \ord(\pi_j S^0)=2\cdot 2\cdot 24\cdot 1=96$. By Proposition~\ref{prop:two-cell-integral-tests},
\[
F=96f: \Sigma X\longrightarrow X
\]
is a nonzero representation-orbit ghost of infinite additive order.
\end{example}

\begin{remark}
    The rationalization $\Sigma^\infty_+S(\C^2)_\Q$ is the spectrum $\Sph(2)$ appearing in Bohmann's counterexample to the rational $S^1$-equivariant generating hypothesis \cite[Section~4]{Bohmann}. She proved the existence of nonzero rational ghosts through an $\Ext$-group calculation, without the need to construct an explicit map. Our construction specifies an explicit nonzero ghost map on this integral $S^1$-equivariant spectrum, which remains valid rationally.
\end{remark}

\subsection{Induction to the disconnected case}
For disconnected compact Lie groups, we use the induction principle of Proposition~\ref{prop:block-induction}.

\begin{theorem}[Theorem~\ref{thm:intro-two}]\label{thm:compact-two}
For every compact Lie group $G$ of dimension $m>0$, there exists a finite $G$-spectrum $X$ with two free cells and a self-map $F:\Sigma^mX\longrightarrow X$ of infinite additive order, which satisfies $F\circ \Sigma^mF=0$ and for any closed subgroup $H\leq G$ and $V\in RO(H)$
\[
 (S^{-V} \wedge \Res_H^G F)^H=0.
\]
In particular, $F$ is a representation-orbit ghost.
\end{theorem}
\begin{proof}
For $G$ connected, the claim follows from Proposition~\ref{prop:two-cell-integral-tests}. Note that
\[
 \begin{aligned}
 f\circ \Sigma^m f &=(\tilde{u}\circ  \Sigma^m \delta)\circ (\Sigma^m \tilde{u}\circ \Sigma^{2m}\delta)\\ 
 &=\tilde{u}\circ (\Sigma^{2m+1} nu)\circ \Sigma^{2m}\delta\\
 &=n\tilde{u} \circ (\Sigma^{2m+1}u\circ \Sigma^{2m}\delta)\\
 &=n\tilde{u}\circ 0\\
 &=0.
 \end{aligned}
\]
Hence $F\circ \Sigma^m F=0$ as well.

For disconnected $G$, let $G^\circ$ denote its identity component,
which is a normal subgroup of finite index and has dimension $m$.
Let $F_0\colon\Sigma^mX_0\to X_0$ be the $G^\circ$-equivariant map obtained by Proposition~\ref{prop:two-cell-integral-tests}, and consider
\[
 X=\Ind_{G^\circ}^G X_0,\qquad
 F=\Ind_{G^\circ}^G F_0\colon\Sigma^mX\to X.
\]
By Proposition~\ref{prop:block-induction} and Proposition~\ref{prop:finite-index}, $X$ has two free cells as $\Ind^G_{G^\circ}({G^\circ}_+)=G_+$, and $F$ is a representation-orbit ghost of infinite order. Moreover,
\[
 F\circ \Sigma^m F
 =\Ind_{G^\circ}^G(F_0\circ \Sigma^m F_0)=0.
\]
\end{proof}

\begin{remark}
Instead of considering similar constructions of \eqref{eq:defoff} for disconnected compact Lie groups, Theorem~\ref{thm:compact-two} uses induction from $G^\circ$, because the class $u$ of a disconnected group can yield a trivial map $f$ on $\Cof(u)$.
\end{remark}

\section{Infinite composition index for groups other than tori}\label{sec:long}
The goal of this section is to prove the following theorem, which implies Theorem~\ref{thm:intro-long}. We say a $G$-spectrum is {\em $p$-primary} if $p^c\text{Id}_X=0$ for some $c\geq 1.$

\begin{theorem}[refinement of Theorem~\ref{thm:intro-long}]\label{thm:non-tori}
Let $G$ be a compact Lie group other than a torus. There is a prime $p$, depending only on $G$, such that for every $n\geq1$ there is a finite integral $p$-primary $G$-spectrum $X$ and a representation-orbit ghost $h:X\to X$ with \[h^n\neq 0.\]
\end{theorem}

For $n\geq 1$, the construction consists of three steps. First, we extend the natural ghost operation of \cite{MSXZ} to cyclic $p$-groups and use their examples for $C_p$ to obtain a finite integral $p$-primary $C_p$-spectrum on which a power of the endomorphism is nonzero. Second, we choose finite subgroups $T_{pq}\trianglelefteq G_{pq}\leq G$ with $G_{pq}/T_{pq}\cong C_p$ and use inflation and a Dress idempotent to lift the cyclic ghost to a $G_{pq}$-equivariant ghost whose geometric $T_{pq}$-fixed points recover the original map. Finally, we induce a suitable power of this lift from $G_{pq}$ to $G$ and use the geometric $T_{pq}$-fixed points to show that the resulting $G$-equivariant ghost has nonzero $n$th power.

\subsection{Natural operations and a $C_p$-example}

For a finite group $K$, write $A(K)$ for its Burnside ring. Recall that an element of the Burnside ring is completely determined by its {\em marks}, which are ring homomorphisms given on finite $K$-sets $X$ by \[\phi^H:A(K)\rightarrow \Z,\quad [X]\mapsto |X^H|\]for all subgroups $H\leq K$.

We first prove a generalization of \cite[Proposition~5.2]{MSXZ}:

\begin{lemma}\label{lem:cyclic-universal}  For a prime $p$, let $Q=C_{p^a}=\langle g\rangle$ with $a\geq 1$ be a cyclic group. For every genuine $Q$-spectrum $Z$, the natural endomorphism \[\Psi_Z:=(p-[C_{p^a}/C_{p^{a-1}}])(1-g)\] satisfies \eqref{eq:twisted-null}.
\end{lemma}
\begin{proof}
For every proper subgroup $H<Q$, the orbit $C_{p^a}/C_{p^{a-1}}$  is fixed by $H$. Hence $p-[C_{p^a}/C_{p^{a-1}}]$ restricts to zero in $A(H)$, so $\Res_H^Q (\Psi_Z)=0$.  

For the case $H=Q$ and $V\in RO(Q)$, we first show that $\Psi_{S^{V}}$ is null. Under the identification $[S^V,S^V]^{Q}\cong A(Q)$, we regard $\Psi_{S^V}$ as an element of the Burnside ring. When $H$ is proper, the argument above shows that $\Res_H^Q (\Psi_{S^V})=0$. When $H=Q$, since $g$ acts trivially on $S^{V^Q}$, the geometric $Q$-fixed points of $(1-g)$ have degree zero, hence $\phi^Q(\Psi_{S^V})=0$. By the injectivity of mark homomorphisms, $\Psi_{S^V}=0$.

It remains to show that $\Map_Q(S^V,\Psi_Z)=0$. Let $E=\Map_Q(S^V,Z)$, give $E$ the trivial $Q$-action, and consider the evaluation map $\mathrm{ev}\colon S^V\wedge E\to Z$. Since $g$ acts trivially on $E$, we have $\Psi_{S^V\wedge E}=\Psi_{S^V}\wedge\id_E$. We have proved $\Psi_{S^V}=0$, so by naturality of $\Psi$ we have
\begin{equation}
  \Psi_Z\circ\mathrm{ev}
  =\mathrm{ev}\circ\Psi_{S^V\wedge E}
  =\mathrm{ev}\circ(\Psi_{S^V}\wedge\id_E)
  =0.
\end{equation}
By adjunction, the evaluation map corresponds to $\id_E$, so $\Psi_Z\circ\mathrm{ev}$ corresponds to $\Map_Q(S^V,\Psi_Z)$. Thus $\Map_Q(S^V,\Psi_Z)=0$, as desired.
\end{proof}

We also record the following theorem:

\begin{theorem}[{\cite[Theorem~6.2 and Theorem~C]{MSXZ}}]\label{thm:MSXZ-input}
Fix an integer $s\geq 1$. For every sufficiently large integer $k$, the $C_p$-spectrum 
\[B=\Sigma^\infty_+\bigl((\CP^k)^p\bigr)\]
with $C_p$ acting by cyclic permutation of the factors, has a ghost endomorphism $u=\Psi_B$ satisfying
\[u^{s+1}\neq 0\qquad\text{and}\qquad p^c u=0\]
in the integral $C_p$-equivariant stable homotopy category for some integer $c\geq 1$.
\end{theorem}

\begin{proof}
Taking $m=0$ and $n=s+1$ in \cite[Theorem~6.2]{MSXZ} gives $u^{s+1}\neq 0$ for all sufficiently large $k$. For each such $k$, the proof of Theorem~C in \cite{MSXZ} shows that $u$ has finite $p$-power additive order. Thus $p^c u=0$ for some $c\geq 1$. Finally, the map $u=\Psi_B$ is a ghost by Lemma~\ref{lem:cyclic-universal}.
\end{proof}

Next, we use a Moore spectrum to obtain a finite integral $p$-primary example.

\begin{lemma}\label{lem:moore-input}
Fix an integer $s\geq 1$, and choose $(B,u)$ and $c$ as in Theorem~\ref{thm:MSXZ-input}. Let $E=S^0/p^c$ be the Moore spectrum with trivial $C_p$-action and define \[Z=B\wedge E,\qquad v=u\wedge\id_E.\] Then $Z$ is a finite integral $p$-primary $C_p$-spectrum, and $v=\Psi_Z$ is a representation-orbit ghost with $v^s\neq 0$.
\end{lemma}

\begin{proof}
Consider the cofiber sequence \[B\xrightarrow{p^c}B\xrightarrow{i}Z\xrightarrow{\partial}\Sigma B.\] Since $p^c u=0$, applying $[-,B]^{C_p}$ gives a map $d: Z\to B$ with $di=u$. The map $i$ is induced by the bottom cell inclusion $S^0\to E$, so $vi=iu$. Hence \[dv^si=diu^s=u^{s+1}\neq 0.\] It follows that $v^s\neq 0$. Since $E$ has trivial $C_p$-action, by definition $v=\Psi_Z$, so $v$ is a representation-orbit ghost by Lemma~\ref{lem:cyclic-universal}.

Since $B$ and $E$ are both finite, $Z$ is finite. Smashing with a mod-$p^c$ Moore spectrum produces a $p$-primary spectrum.
\end{proof}

\subsection{Lifting cyclic ghosts to a finite subgroup}\label{sec:defofsubgroups}

Let $T$ be a maximal torus of $G$ and put $W=N_G(T)/T$. Restricting the map $G\rightarrow G/G^\circ=\pi_0G$ to $N_G(T)$ gives a short exact sequence 
\[ 1\longrightarrow N_{G^\circ}(T)/T\longrightarrow W \longrightarrow\pi_0G\longrightarrow 1\]
The Weyl group $N_{G^\circ}(T)/T$ of $G^\circ$ is finite, and compactness of $G$ implies that $\pi_0G$ is finite. Hence $W$ is finite. If $G$ is not a torus, then either $G^\circ$ is nonabelian, in which case $N_{G^\circ}(T)/T$ is nontrivial, or $G$ is disconnected, in which case $\pi_0G$ is nontrivial. In either case, $W$ is nontrivial. For the rest of this section, fix a prime $p$ dividing $|W|$.

\begin{lemma}\label{lem:normalizerTq}
Fix a prime $q\neq p$. There is a finite abelian $q$-group $T_q\leq T$ such that \[C_G(T_q)=C_G(T),\qquad N_G(T_q)=N_G(T).\]
\end{lemma}
\begin{proof}
Consider the following increasing chain of subgroups for $\ell\geq 1$:\[T[q^\ell]=\{t\in T\mid t^{q^\ell}=1\}.\]Since $\bigcup_{\ell\geq1}T[q^\ell]$ is dense in $T$, the descending chain of centralizers $C_G(T[q^\ell])$ satisfies \[\bigcap_{\ell\geq 1} C_G(T[q^\ell])=C_G(T).\] By the descending chain condition for closed subgroups of compact Lie groups, the equality $C_G(T[q^\ell])=C_G(T)$ holds for sufficiently large $\ell$. Fix such an $\ell$ and set $T_q=T[q^\ell]$. Since $T$ is a maximal torus of $G^\circ$, we have $C_{G^\circ}(T)=T$ and hence $C_G(T_q)^\circ=T$.

It remains to show that $N_G(T_q)=N_G(T)$. Every element of $N_G(T)$ preserves $T[q^\ell]$, so $N_G(T)\subseteq N_G(T_q)$. Conversely, every element of $N_G(T_q)$ normalizes $C_G(T_q)$ and therefore preserves its identity component, which is $T$. This gives the reverse inclusion.
\end{proof}

Now we choose an element $w\in W$ of order $p$. We first lift $w$ to an element $g$ of $p$-power order in $N_G(T)$. To do this, we first pick an arbitrary lift $x$. The compact abelian Lie group $H=\overline{\langle x\rangle}$ maps onto $\langle w\rangle \cong C_p$. Such a map must be trivial on the torus and the coprime-to-$p$ part of $H$, so the $p$-primary part of $H$ contains a desired lift $g$. 

Put $G_p=\langle g\rangle$, then we have $T_p:=G_p\cap T=\langle g^p\rangle$. Define 
\[G_{pq}=T_qG_p,\qquad T_{pq}=G_{pq}\cap T.\] We will regard $G_{pq}$ and $T_{pq}$ as appropriate approximations of $G$ and $T$.

Since $G_p$ normalizes $T_q$ and their orders are coprime, 
\[G_{pq}=T_q\rtimes G_p,\qquad G_{pq}/T_q\cong G_p.\]
In particular, $T_q$ is the unique Sylow $q$-subgroup of $G_{pq}$. An element $tc\in G_{pq}$, with $t\in T_q$ and $c\in G_p$, lies in $T$ precisely when $c\in T_p$. Both $T_q$ and $T_p$ lie in the torus, so
\[T_{pq}=T_q\times T_p,\qquad G_{pq}/T_{pq}\cong G_p/T_p\cong C_p.\]

The following diagram summarizes the finite subgroups constructed above, with the corresponding quotients labelled along the connecting segments.

\begin{figure}[!htbp]
\centering
\begin{tikzpicture}[x=1.15cm,y=1cm,scale=0.85]
  \node[subgroup] (K)   at (0,4)   {$G_{pq}$};
  \node[subgroup] (N)   at (-2,2)  {$T_{pq}$};
  \node[subgroup] (Gp)  at (2,2)   {$G_p$};
  \node[subgroup] (Tq)  at (-4,0)  {$T_q$};
  \node[subgroup] (Tp)  at (0,0)   {$T_p$};
  \node[subgroup] (one) at (-2,-2) {$1$};

  \draw[normal inclusion] (K) --
    node[quotient] {$C_p$} (N);
  \draw[general inclusion] (K) --
    node[quotient] {$G_{pq}/G_p$} (Gp);
  \draw[normal inclusion] (N) --
    node[quotient] {$T_p$} (Tq);
  \draw[normal inclusion] (N) --
    node[quotient] {$T_q$} (Tp);
  \draw[normal inclusion] (Gp) --
    node[quotient] {$C_p$} (Tp);
  \draw[normal inclusion] (Tq) --
    node[quotient] {$T_q$} (one);
  \draw[normal inclusion] (Tp) --
    node[quotient] {$T_p$} (one);

\end{tikzpicture}
\caption{The finite subgroups and their quotients.
Solid segments indicate normal subgroups and are labelled by
the quotient groups.}
\label{fig:finite-subgroups}
\end{figure}
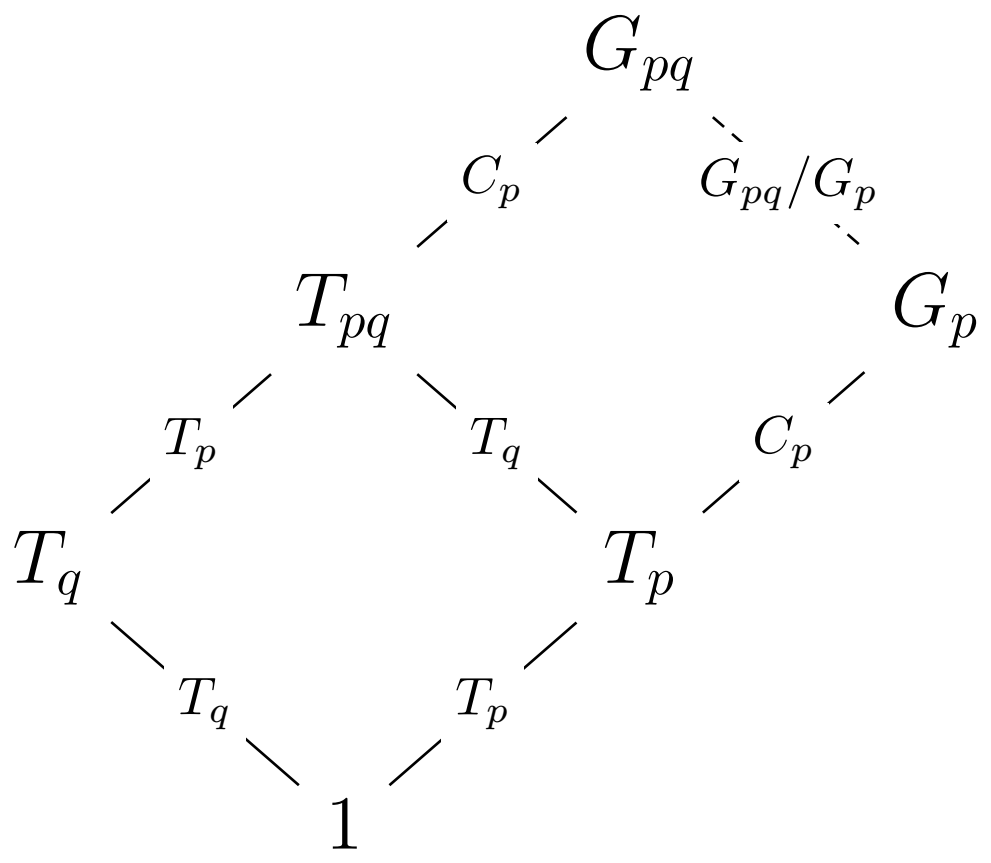

\begin{example}
For $G=\text{Pin}(2)$, we may choose $p=2$, $q=3$, $T_q=C_3\leq S^1$, and $g=j$. Then
\[G_p=\langle j\rangle \cong C_4\qquad T_p=\langle -1\rangle \cong C_2,\]
\[G_{pq} \cong C_3\rtimes C_4,\qquad T_{pq}\cong C_6.\]
The same subgroups work for $SU(2)$, whose torus normalizer is $\text{Pin}(2)$.
\end{example}

A finite group is $p$-perfect if it has no nontrivial $p$-group quotient. Write $O^p(H)$ for the smallest normal subgroup of $H$ such that the quotient is a $p$-group. Then $O^p(H)$ is $p$-perfect. The following Dress idempotent theorem associates a $p$-local Burnside idempotent to each conjugacy class of $p$-perfect subgroups. 

\begin{theorem}[{\cite[Proposition~2]{DressSolvable}}]\label{thm:dress}
Let $K$ be a finite group. The primitive idempotents of $A(K)_{(p)}$
are indexed by the $K$-conjugacy classes of $p$-perfect subgroups $L\leq K$. The idempotent $e_L$ is characterized by its marks for $H\leq K$:
\[\phi^H(e_L)=
\begin{cases}
    1 & \text{if $O^p(H)$ is $K$-conjugate to $L$,}\\
    0 & \text{otherwise.}
  \end{cases}
\]
\end{theorem}

By the construction, $G_{pq}$ has order $p^aq^b$ for some $a,b\geq 1$, while $T_q$ has order $q^b$ and is normal in $G_{pq}$. So $T_q$ is the largest $p$-perfect subgroup in $G_{pq}$ and Theorem~\ref{thm:dress} gives an idempotent $e_q \in A(G_{pq})_{(p)}$. 

Specializing to this idempotent, Proposition~\ref{prop:equivofcat} has the following concrete form. 

\begin{lemma}\label{lem:dress}
The Dress idempotent $e_q$ has mark one precisely at the subgroups containing $T_q$. Geometric $T_q$-fixed points induce an equivalence
\begin{equation}\label{eq:dress-equivalence}
   \Phi^{T_q}:e_q\,\Sp^{G_{pq}}_{(p)}\xrightarrow{\ \simeq\ }\Sp^{G_{pq}/T_q}_{(p)}  
\end{equation}
with inverse $Z\mapsto e_q\, \Inf_{G_{pq}/T_q}^{G_{pq}}Z.$ A map $f:X\rightarrow Y$ in the $e_q$-summand is a representation-orbit ghost if and only if $\Phi^{T_q}f$ is a representation-orbit ghost. Moreover, the inverse functor sends finite integral $p$-primary $G_{pq}/T_q$-spectra to finite integral $p$-primary $G_{pq}$-spectra.
\end{lemma}

\begin{proof} 
We first prove the claim on the marks of $e_q$. If $H$ is a subgroup of $G_{pq}$ that contains $T_q$, then $H/T_q$ is a $p$-group and every map from $H$ to a $p$-group must vanish on the $q$-group $T_q$. Hence $O^p(H)=T_q$. Conversely, since $T_q$ is normal, if $O^p(H)$ is conjugate to $T_q$ then $O^p(H)=T_q$ and $T_q\leq H.$ This proves the assertion on marks of $e_q$.

Recall that $\cF[T_q]$ consists of the subgroups of $G_{pq}$ that do not contain $T_q$. Consider the composite
\[e_qS_{(p)}\longrightarrow S_{(p)}\longrightarrow\widetilde{E}\cF[T_q]\wedge S_{(p)}.\] 
Apply geometric $H$-fixed points and forget the residual Weyl group action. If $T_q\leq H$, both arrows are equivalences; If $T_q\nleq H$, the source and target of the composite are both contractible. Since the underlying geometric fixed points for all $H\leq G_{pq}$ detect equivalences, the composite is an equivalence. Proposition~\ref{prop:equivofcat} now gives \eqref{eq:dress-equivalence} with inverse $Z\mapsto e_q\,\Inf_{G_{pq}/T_q}^{G_{pq}}Z$.

By Proposition~\ref{prop:geometric-colimit}, geometric $T_q$-fixed points preserve representation-orbit ghosts. Conversely, suppose that $\Phi^{T_q}f$ is a representation-orbit ghost. Fix $H\leq G_{pq}$ and a virtual $H$-representation $V$. If $T_q$ is not contained in $H$, then every mark of the restriction of $e_q$ to $H$ is zero, so 
\[\Res^{G_{pq}}_H f=0.\] If $T_q\leq H$, apply the geometric $T_q$-fixed points. For $X\in e_q\,\Sp^{G_{pq}}_{(p)}$, we have natural isomorphisms
\begin{equation}\label{eq:Tq-geometric}
\begin{aligned}
  \pi_V^H(X)
  &= [S^V_{(p)},\Res_H^{G_{pq}}X]^H\\
  &\cong
  [\Res_H^{G_{pq}}(e_qS^0_{(p)})\wedge S^V,
   \Res_H^{G_{pq}}X]^H\\
  &\cong
  \bigl[
    \Phi^{T_q}\bigl(\Res_H^{G_{pq}}(e_qS^0_{(p)})\wedge S^V\bigr),
    \Phi^{T_q}\Res_H^{G_{pq}}X
  \bigr]^{H/T_q}\\
  &\cong
  [S^{V^{T_q}}_{(p)},
   \Res_{H/T_q}^{G_{pq}/T_q}\Phi^{T_q}X]^{H/T_q}\\
  &= \pi_{V^{T_q}}^{H/T_q}(\Phi^{T_q}X).
\end{aligned}
\end{equation}
Here the first isomorphism comes from the splitting of $\Res_{H}^{G_{pq}}S^0_{(p)}$ and $(1-e_q)X=0$. The second isomorphism is Proposition~\ref{prop:equivofcat}. The third isomorphism comes from identification $\Phi^{T_q}(\Res^{G_{pq}}_H(e_qS^0_{(p)})) \simeq S^0_{(p)}$.
Naturality of the isomorphisms in \eqref{eq:Tq-geometric} implies $\pi_V^H(f)$ corresponds to  $\pi_{V^{T_q}}^{H/T_q}(\Phi^{T_q}f),$ which is zero by assumption. Since $H$ and $V$ are arbitrary, $f$ is a representation-orbit ghost.

Finally, for any finite integral $p$-primary $G_{pq}/T_q$-spectrum $Z$, the inflation functor preserves finite cells and the relation $p^c\id_Z=0$. Hence $\Inf_{G_{pq}/T_q}^{G_{pq}}Z$ is finite integral $p$-primary, so is its $e_q$-summand.
\end{proof}

\begin{proposition}\label{prop:lifted-cyclic}
For any $s\geq 1$, there exists a finite integral $p$-primary $G_{pq}$-spectrum $Y$ and a ghost endomorphism $f:Y\rightarrow Y$ such that 
\[\Phi^{T_{pq}}(f^s)\neq 0\] 
in $\Sp^{C_p}$.
\end{proposition}
\begin{proof}
By Lemma~\ref{lem:moore-input}, there is a $C_p$-spectrum $Z$ and a ghost endomorphism $v=\Psi_Z$ satisfying $v^s\neq 0$. We will first inflate $(Z,v)$ along $G_p\rightarrow G_p/T_p\cong C_p$, and then use Lemma~\ref{lem:dress} to lift from $G_p\cong G_{pq}/T_q$ to $G_{pq}.$

For the first inflation, let
\[\widetilde Z=\Inf^{G_p}_{C_p}Z,\qquad \widetilde v=\Inf_{C_p}^{G_p}v.\]
The free $C_p$-orbit inflates to $G_p/T_p$, and a generator $g$ of $G_p$ acts on $\widetilde{Z}$ by its image in $C_p$. Therefore 
\begin{equation}
 \widetilde{v}=(p-[G_p/T_p])(1-g)=\Psi_{\widetilde{Z}}.   
\end{equation}
Lemma~\ref{lem:cyclic-universal} shows that $\widetilde{v}$ satisfies \eqref{eq:twisted-null}.

For the second inflation, identify $G_p$ with $G_{pq}/T_q$, and apply the inverse equivalence of Lemma~\ref{lem:dress}. Define
\[Y=e_q\,\text{Inf}^{G_{pq}}_{G_p}\widetilde{Z},\qquad f=e_q\,\text{Inf}^{G_{pq}}_{G_p} \widetilde{v}.\] Since inflation preserves finiteness and the $p$-torsion of the identity map, Lemma~\ref{lem:dress} implies $Y$ is finite integral, $p$-primary.

By the construction, we have 
\[(\Phi^{T_q}Y,\Phi^{T_q}f)\simeq (\widetilde{Z},\widetilde{v}).\] Therefore $f$ is a representation-orbit ghost. By the transitivity of geometric fixed points, we have the equivalence
\[(\Phi^{T_{pq}}Y,\Phi^{T_{pq}}f)\simeq (\Phi^{T_p}\widetilde Z,\Phi^{T_p}\widetilde v)\simeq (Z,v).\]
This implies $\Phi^{T_{pq}}(f^s)=v^s\neq 0$, as desired.
\end{proof}

\subsection{Induction to the ambient group}

\begin{lemma}\label{lem:induction-detection}
Let $G_{pq}$ and $T_{pq}$ be the finite subgroups constructed above. Let $f$ be a map between $G_{pq}$-spectra. Then
\[
 \Phi^{T_{pq}}f\neq0\quad\Longrightarrow\quad
 \Ind_{G_{pq}}^G f\neq0.
\]
Here $\Phi^{T_{pq}}f$ is a map of genuine $C_p$-spectra.
\end{lemma}
\begin{proof} 
Consider the $T_{pq}$-fixed points of the orbit $G/G_{pq}$. A coset $xG_{pq}$ is fixed by $T_{pq}$ precisely when $x^{-1}T_{pq}x\leq G_{pq}$. Since $T_q\leq T_{pq}$, we have $x^{-1}T_qx\leq G_{pq}$. Note that $T_q$ is the unique Sylow $q$-subgroup of $G_{pq}$, so $x^{-1}T_{q}x=T_q$. Hence $x\in N_G(T_q)$. By Lemma~\ref{lem:normalizerTq}, in fact $x\in N_G(T)$, and we have $x^{-1}T_{pq}x\leq G_{pq}\cap T=T_{pq}$. The equality holds since $T_{pq}$ is finite. Thus, we have 
\begin{equation}\label{eq:fixed-point-calc}
(G/G_{pq})^{T_{pq}}=N_G(T_{pq})/G_{pq}.
\end{equation}
For any based $G_{pq}$-space $B$, \eqref{eq:fixed-point-calc} leads to a natural homeomorphism
\cite[proof of Lemma~3.9]{BGH}
\begin{equation}
(N_G(T_{pq})/T_{pq})_+\wedge_{C_p} B^{T_{pq}}\xrightarrow{\cong}(G_+\wedge_{G_{pq}}B)^{T_{pq}},\qquad [xT_{pq},b]\longmapsto[x,b].
\end{equation}
Passing to suspension spectra $\Sigma^{\infty}_{G_{pq}}B$, we obtain
\begin{equation}
  (N_G(T_{pq})/T_{pq})_+\wedge_{C_p}\Phi^{T_{pq}}\Sigma^{\infty}_{G_{pq}}B \simeq \Phi^{T_{pq}}(\Ind_{G_{pq}}^G \Sigma^{\infty}_{G_{pq}}B).
\end{equation}
Since every genuine spectrum can be built from orbit suspension spectra under homotopy colimits, which are preserved by restriction, induction, and geometric fixed points, we obtain a natural equivalence of $N_G(T_{pq})/T_{pq}$-spectra
\begin{equation}\label{eq:equivspec}
  (N_G(T_{pq})/T_{pq})_+\wedge_{C_p}\Phi^{T_{pq}}X \simeq \Phi^{T_{pq}}(\Ind_{G_{pq}}^G X).
\end{equation}

The identity component of $N_G(T_{pq})/T_{pq}$ is $T/T_{pq}$. Since $G_{pq}\cap T=T_{pq}$, distinct elements of $C_p\cong G_{pq}/T_{pq}$ lie in distinct connected components of $N_G(T_{pq})/T_{pq}$. Send each component meeting $C_p$ to the image, and collapse all remaining components to the basepoint. This gives a continuous retraction of $(N_G(T_{pq})/T_{pq})_+$ onto $(C_p)_+$.

To recover $\Phi^{T_{pq}}X$ from the left hand side of \eqref{eq:equivspec}, it suffices to show that $(C_p)_+$ is a retract of $(N_G(T_{pq})/T_{pq})_+$. Indeed, after restricting \eqref{eq:equivspec} to $C_p$, smashing the inclusion and the retraction over $C_p$ with $\Phi^{T_{pq}}X$ gives natural maps of $C_p$-spectra
\begin{equation}
\Phi^{T_{pq}}X\xrightarrow{i_X} \Phi^{T_{pq}}(\Ind_{G_{pq}}^G X)\xrightarrow{r_X}\Phi^{T_{pq}}X,\qquad r_Xi_X=\text{id}.
\end{equation}
Thus $\Phi^{T_{pq}}X$ is a retract of $\Phi^{T_{pq}}(\Ind_{G_{pq}}^G X)$. Consequently, for a map $f: X\to Y$, naturality gives $\Phi^{T_{pq}}f\ne0$ implies $\Ind_{G_{pq}}^G f\ne0$.
\end{proof}

Now we are ready to prove the main theorem of this section.
\begin{proof}[Proof of Theorem~\ref{thm:non-tori}]
Recall that we choose a prime $p$ dividing $|W|$ and fix a prime $q\neq p$. Construct subgroups $T_q, T_{pq}$ and $G_{pq}$ as above. Given $n\geq1$, put $b=\dim G+1$. Take $(Y,f)$ from Proposition~\ref{prop:lifted-cyclic} with $s=bn$, and put \[X=\Ind_{G_{pq}}^G Y,\qquad h=\Ind_{G_{pq}}^G(f^b).\]
Induction sends each $G_{pq}$-cell to a single $G$-cell and preserves retracts and the $p$-primary property. Hence $X$ is finite integral and $p$-primary.

By Proposition~\ref{prop:block-induction}, $h$ is a representation-orbit ghost. By the choice of $f$, \[\Phi^{T_{pq}}(f^{bn})\neq0.\] Consequently, Lemma~\ref{lem:induction-detection} gives
\[h^n=\Ind_{G_{pq}}^G(f^{bn})\neq 0.\qedhere \]
\end{proof}

\section{Lower bound for the composition index of tori}
\label{sec:integral-torus}

In this section, we will prove Theorem~\ref{thm:intro-torus}, which we restate here.

\begin{theorem}[Theorem~\ref{thm:intro-torus}]
    Let $T=(S^1)^r$ with $r\geq 1$. Then $\CompIndex(T)\geq r+1$. Equivalently, $\cI_T^r\ne0$.
\end{theorem}

Let
\begin{equation}\label{eq:torus-hopf-product}
 X=S^{2^2+1}\times\cdots\times S^{2^{r+1}+1}
\end{equation}
be a free $T$-space, with the $i$th coordinate circle $S_i^1$ acting on the $i$th sphere by scalar multiplication. The action $S_i^1\times X\to X$ stabilizes to
\[
 \Sigma^\infty_+(S_i^1\times X)
 \simeq\Sigma^\infty_+X\vee\Sigma\Sigma^\infty_+X
 \xrightarrow{(\id,\sigma_i)}\Sigma^\infty_+X .
\]
Since this circle action is the restriction of the $T$-action, $\sigma_i$ acts by multiplication by $u_i$ on the $T_+$-module $\Sigma^\infty_+X$,
\[
 \Sigma\Sigma^\infty_+X\xrightarrow{u_i}
 T_+\wedge\Sigma^\infty_+X\longrightarrow\Sigma^\infty_+X ,
\]
where $u_i\in\pi_1T_+$ is the image of $u\in\pi_1 S^1_+$ from Example~\ref{ex:twocellS1} under $S_i^1\hookrightarrow T$. The next lemma detects the nontriviality of the composite $\sigma_r\circ\cdots\circ\sigma_1$.

\begin{lemma}\label{lem:torus-module-trace}
The composite
\begin{equation}\label{eq:torus-action-composite}
 \sigma_r\circ\cdots\circ\sigma_1
 \colon\Sigma^r\Sigma^\infty_+X\longrightarrow\Sigma^\infty_+X
\end{equation}
has $T_+$-module trace
\begin{equation}\label{eq:torus-module-trace}
 \left(\prod_{i=1}^r(2^i+1)\right)u_r\cdots u_1\in\pi_rT_+ .
\end{equation}
\end{lemma}

\begin{remark}\label{rmk:trace}
By Example~\ref{ex:twocellS1},
\[
 \alpha_T=\pm(u_r+\eta)\cdots(u_1+\eta)\in\pi_rT_+ .
\]
Since $2\eta=0$, the product $u_r\cdots u_1$ agrees with $\pm\alpha_T$ modulo $2$-torsion. Its integral Hurewicz image therefore generates $H_r(T;\Z)$, so $u_r\cdots u_1$ has infinite additive order. In particular, the composite~\eqref{eq:torus-action-composite} has nonzero trace and is therefore nonzero.
\end{remark}

After taking representation-orbit fixed points, however, each $\sigma_i$ induces the zero map in homology over every field.

\begin{lemma}\label{lem:torus-homology-operations}
For every field $k$, closed subgroup $H\leq T$, and $V\in RO(H)$,
\[
 Hk\wedge\bigl(S^{-V}\wedge\Res_H^T\sigma_i\bigr)^H=0
\]
as a map of $Hk$-modules.
\end{lemma}

We now combine Lemmas~\ref{lem:torus-module-trace} and~\ref{lem:torus-homology-operations} to prove Theorem~\ref{thm:intro-torus}.

\begin{proof}[Proof of Theorem~\ref{thm:intro-torus}]
Set $N=\dim X+2$ and take the $N$-skeleton $\sk_N H\F_2$, which is finite since $H\F_2$ is of finite type.
For $1\leq i\leq r$, define $f_i$ by

\[
 \begin{aligned}
 f_i\colon (\sk_N H\F_2)^{\wedge(i-1)}\wedge\Sigma^{r-i+1}\Sigma^\infty_+X
 &\xrightarrow{\sigma_i} (\sk_N H\F_2)^{\wedge(i-1)}\wedge\Sigma^{r-i}\Sigma^\infty_+X \\
 &\longrightarrow (\sk_N H\F_2)^{\wedge i}\wedge\Sigma^{r-i}\Sigma^\infty_+X ,
 \end{aligned}
\]
where the second arrow is induced by the inclusion of the bottom cell $S^0\to\sk_N H\F_2$. We claim that $f_i\in\cI_T$ for all $i$ and that their composite
\begin{equation}\label{eq:torus-ghost-composite}
 f_r\circ\cdots\circ f_1\colon \Sigma^r\Sigma^\infty_+X
 \longrightarrow (\sk_N H\F_2)^{\wedge r}\wedge\Sigma^\infty_+X
\end{equation}
is nonzero. Thus $\cI_T^{\,r}\ne0$, proving Theorem~\ref{thm:intro-torus}.

For any closed subgroup $H\leq T$ and $V\in RO(H)$, let $Y=(S^{-V}\wedge\Res_H^T\Sigma^\infty_+X)^H$. By Lemma~\ref{lem:torus-homology-operations}, the induced map
\[
 H\F_2\wedge\Sigma Y\xrightarrow{H\F_2\wedge\sigma_i} H\F_2\wedge Y
\]
is zero, so its adjoint
\begin{equation}\label{eq:torus-tested-adjoint}
 \Sigma Y\xrightarrow{\sigma_i}Y\longrightarrow H\F_2\wedge Y
\end{equation}
is also zero.
Consider the exact sequence
\begin{equation}\label{eq:torus-skeleton-sequence}
 \bigl[\Sigma Y,\Sigma^{-1}(H\F_2/\sk_N H\F_2)\wedge Y\bigr]
 \longrightarrow [\Sigma Y,\sk_N H\F_2\wedge Y]
 \longrightarrow [\Sigma Y,H\F_2\wedge Y].
\end{equation}
Since $\Sigma^\infty_+X$ is a free $T$-spectrum, by the Adams isomorphism \cite[Theorem~II.7.1]{LMS} we have
\begin{equation}\label{eq:torus-thom-test}
 Y\simeq\Sigma^{\dim H}(X/H)^{-(X\times_H V)}.
\end{equation}
Thus $Y$ has cells in $[a,a+\dim(X/H)]\subset[a,a+N-2]$, where $a=\dim H-|V|$. In the first group of~\eqref{eq:torus-skeleton-sequence}, the source has cells in degrees at most $a+N-1$ and the target has cells in degrees at least $a+N$. Thus
\[
 \bigl[\Sigma Y,\Sigma^{-1}(H\F_2/\sk_N H\F_2)\wedge Y\bigr]=0.
\]
The last arrow of~\eqref{eq:torus-skeleton-sequence} is therefore injective, so~\eqref{eq:torus-tested-adjoint} implies that
\[
 \Sigma Y\xrightarrow{\sigma_i}Y\longrightarrow\sk_N H\F_2\wedge Y
\]
is zero. Since smashing with a finite spectrum commutes with fixed points,
\[
 \bigl(S^{-V}\wedge\Res_H^T f_i\bigr)^H
 =\Sigma^{r-i}(\sk_N H\F_2)^{\wedge(i-1)}\wedge
  \bigl(\Sigma Y\longrightarrow \sk_N H\F_2\wedge Y\bigr)=0.
\]
Hence $\pi_V^H(f_i)=0$ for all $H,V$, so $f_i\in\cI_T$.

To prove that~\eqref{eq:torus-ghost-composite} is nonzero, we postcompose it with the map induced by
\[
 (\sk_N H\F_2)^{\wedge r}\longrightarrow(H\F_2)^{\wedge r}\xrightarrow{\mu}H\F_2
\]
and show that the resulting map
\[
 \Sigma^r\Sigma^\infty_+X\xrightarrow{\sigma_r\circ\cdots\circ\sigma_1}
 \Sigma^\infty_+X\longrightarrow H\F_2\wedge\Sigma^\infty_+X
\]
is nonzero. By adjunction, it suffices to show that
\begin{equation}\label{eq:torus-ghost-adjoint}
 H\F_2\wedge(\sigma_r\circ\cdots\circ\sigma_1)\colon
 H\F_2\wedge\Sigma^r\Sigma^\infty_+X
 \longrightarrow H\F_2\wedge\Sigma^\infty_+X
\end{equation}
is nonzero. Forgetting to $H\F_2\wedge T_+$-modules, we find by Lemma~\ref{lem:torus-module-trace} that its trace is
\[
 \left(\prod_{i=1}^r(2^i+1)\right)u_r\cdots u_1
 =u_r\cdots u_1=[T]\in\pi_r(H\F_2\wedge T_+)\cong H_r(T;\F_2).
\]
Since $[T]\ne0$, \eqref{eq:torus-ghost-adjoint} is nonzero, and so is~\eqref{eq:torus-ghost-composite}.
\end{proof}

\begin{remark}
For any prime $p$, we can replace $H\F_2$ by $H\F_p$ and each $S^{2^{i+1}+1}$ by $S^{2p^i+1}$ in the construction above and still obtain $r$ representation-orbit ghosts with nonzero composite.
\end{remark}

It remains to prove Lemmas~\ref{lem:torus-module-trace} and~\ref{lem:torus-homology-operations}.

\begin{proof}[Proof of Lemma~\ref{lem:torus-module-trace}]
Since each $\sigma_i$ is multiplication by $u_i$, the composite~\eqref{eq:torus-action-composite} is
\[
 \Sigma^r\Sigma^\infty_+X\xrightarrow{u_r\cdots u_1}
 T_+\wedge\Sigma^\infty_+X\longrightarrow\Sigma^\infty_+X.
\]
Its trace is therefore
\[
 \begin{aligned}
 \tr_{T_+}(\sigma_r\circ\cdots\circ\sigma_1)
 &=u_r\cdots u_1\,\tr_{T_+}(\id_{\Sigma^\infty_+X})\\
 &=u_r\cdots u_1\,\chi_{T_+}(\Sigma^\infty_+X)\\
 &=\left(\prod_{i=1}^r(2^i+1)\right)u_r\cdots u_1,
 \end{aligned}
\]
where the Euler characteristic counts the $\prod_{i=1}^r(2^i+1)$ free $T$-cells of $X$, all of which lie in even dimensions.
\end{proof}

To prove Lemma~\ref{lem:torus-homology-operations}, we need the following property of the cohomology ring $H^*(X/K;k)$, where $K$ is a closed subgroup of $T$ and $k$ is a field.

\begin{lemma}\label{lem:torus-euler-annihilator}
Let $k$ be a field and $q\colon X/K\to X/T$ the quotient map for a closed subgroup $K\leq T$.
In the ring $H^*(X/K;k)$, we have $\Ann(e)\subseteq(e)$ for every nonzero $e\in q^*H^2(X/T;k)$.
\end{lemma}

With Lemma~\ref{lem:torus-euler-annihilator}, we can now prove Lemma~\ref{lem:torus-homology-operations}.

\begin{proof}[Proof of Lemma~\ref{lem:torus-homology-operations}]
By the Adams isomorphism~\eqref{eq:torus-thom-test}, we have
\begin{equation}\label{eq:torus-thom-action-component}
 \bigl(S^{-V}\wedge\Res_H^T\sigma_i\bigr)^H\colon
 \Sigma^{\dim H+1}(X/H)^{-(X\times_H V)}
 \longrightarrow \Sigma^{\dim H}(X/H)^{-(X\times_H V)} .
\end{equation}
It suffices to show that~\eqref{eq:torus-thom-action-component} induces zero on $Hk$-cohomology.

If $-(X\times_H V)$ is not $k$-orientable, then $\cha k\ne2$. Let $H'$ be the kernel of the orientation character $\det_V\colon H\to\{\pm1\}$. Then $X/H'\to X/H$ is the orientation double cover, and the pullback $-(X\times_{H'}V)$ is orientable over $X/H'$. Consider the Serre spectral sequence
\[
 E_2^{s,t}=H^s\!\left(C_2; H^t\!\left((X/H')^{-(X\times_{H'} V)};k\right)\right)
 \Longrightarrow H^{s+t}\!\left((X/H)^{-(X\times_H V)};k\right).
\]
The coefficient can be described using the Thom isomorphism as
\[
 H^t\!\left((X/H')^{-(X\times_{H'} V)};k\right)=H^{t+|V|}(X/H';k)\,U ,
\]
where $U$ is the Thom class. Its $C_2$-action is induced by the nontrivial deck transformation of $X/H'$, given by translation by some element $\tau\in H\setminus H'$. Since $\det_V(\tau)=-1$, we have $\tau^*(U)=-U$. On the other hand, since $T$ is connected, a path from $\tau$ to $1$ in $T$ induces a homotopy from the deck transformation to the identity on $X/H'$. Thus $\tau^*(x)=x$ for $x\in H^*(X/H';k)$, and the generator of $C_2$ acts on the coefficients by
\[
 \tau^*(xU)=\tau^*(x)\tau^*(U)=-xU .
\]
Since $-1\ne1$ in $k$, we have
\[
 E_2^{0,t}
 =H^0\!\left(C_2;H^t\!\left((X/H')^{-(X\times_{H'} V)};k\right)\right)
 =H^t\!\left((X/H')^{-(X\times_{H'} V)};k\right)^{C_2}=0 .
\]
Furthermore, since $\cha k\ne2$, the cohomology of $C_2$ vanishes in positive degrees. Thus $E_2=0$ and hence
\[
 H^*\!\left((X/H)^{-(X\times_H V)};k\right)=0 ,
\]
proving the lemma in this case.

Now suppose that $-(X\times_H V)$ is $k$-orientable. Then by the Thom isomorphism, we have
\[
 H^*\!\left((X/H)^{-(X\times_H V)};k\right)=H^{*+|V|}(X/H;k)\,U,
\]
where $U$ is the Thom class. Recall that $\sigma_i$ is the suspended component of the action map \mbox{$S_i^1\times X\to X$} under the stable splitting $(S_i^1)_+\simeq S^0\vee S^1$. By the naturality of the Adams and Thom isomorphisms,~\eqref{eq:torus-thom-action-component} sends $xU$ to $\sigma_i^*(x)U$, with $\sigma_i^*(x)$ determined by the induced action map $a_i\colon S_i^1\times X/H\to X/H$ via
\[
 \begin{aligned}
 a_i^*\colon H^*(X/H;k)&\longrightarrow H^*(S_i^1\times X/H;k)
 \cong H^*(S_i^1;k)\otimes_k H^*(X/H;k),\\
 x&\longmapsto 1\otimes x+u_i\otimes\sigma_i^*(x),
 \end{aligned}
\]
where $u_i\in H^1(S_i^1;k)$ is the generator.

Since $H\cap S_i^1$ acts trivially on $X/H$, $a_i$ factors as
\[
 a_i\colon\ S_i^1\times X/H \longrightarrow S_i^1/(H\cap S_i^1)\times X/H \xrightarrow{a} X/H .
\]
If $S_i^1\le H$, then $a_i$ is the projection, so $a_i^*(x)=1\otimes x$ and $\sigma_i^*(x)=0$. Otherwise $H\cap S_i^1$ is cyclic of order $n$, and so the first map is an $n$-fold covering. Let $K=HS_i^1$ be the product subgroup of~$T$, so $K/H\cong S_i^1/(H\cap S_i^1)$. Under this isomorphism, the second map $a$ is the action map of the principal $K/H$-bundle $\pi\colon X/H\to X/K$ and can be recovered from the pullback bundle:
\[
 \begin{tikzcd}[column sep=large,row sep=large]
 K/H\times X/H \arrow[r,"a"] \arrow[d,"\operatorname{pr}_2"'] &
 X/H \arrow[d,"\pi"]\\
 X/H \arrow[r,"\pi"'] & X/K.
 \end{tikzcd}
\]
Let $e\in H^2(X/K;k)$ be the Euler class of $\pi$. Considering the Gysin sequences, we have the following commutative diagram
\begin{equation}\label{eq:torus-gysin-square}
 \begin{tikzcd}[column sep=1.9em,row sep=normal]
 H^j(X/K) \arrow[r,"\pi^*"] \arrow[d,"\pi^*"'] &
 H^j(X/H) \arrow[r,"\pi_!"] \arrow[d,"a^*"'] &
 H^{j-1}(X/K) \arrow[r,"\smile\,e"] \arrow[d,"\pi^*"'] &
 H^{j+1}(X/K) \arrow[d,"\pi^*"]\\
 H^j(X/H) \arrow[r,"\operatorname{pr}_2^*"'] &
 H^j(K/H\times X/H) \arrow[r,"(\operatorname{pr}_2)_!"'] &
 H^{j-1}(X/H) \arrow[r,"0"'] & H^{j+1}(X/H).
 \end{tikzcd}
\end{equation}
Therefore,
\[
 \sigma_i^*(x)=n\,(\operatorname{pr}_2)_!a^*(x)=n\pi^*\pi_!(x).
\]

If $n=0$ in $k$, this proves $\sigma_i^*=0$. If $n\ne0$ in $k$, $\sigma_i^*=0$ if and only if $\pi^*\pi_!=0$, so it suffices to show that $\im(\pi_!)\subseteq\ker(\pi^*)$. By~\eqref{eq:torus-gysin-square}, we have $\im(\pi_!)=\Ann(e)$ and $\ker(\pi^*)=(e)$. By Lemma~\ref{lem:torus-euler-annihilator}, it therefore suffices to show that $e\ne0$ and $e\in q^*H^2(X/T;k)$, where $q\colon X/K\to X/T$ is the quotient map.

Consider the maps of circle bundles
\[
 \begin{tikzcd}[column sep=large,row sep=2.1em]
 S_i^1 \arrow[r,equal] \arrow[d] &
 S_i^1 \arrow[r] \arrow[d] & K/H \arrow[d]\\
 S^{2^{i+1}+1} \arrow[r] \arrow[d] &
 X \arrow[r] \arrow[d] & X/H \arrow[d,"\pi"]\\
 \CP^{2^i} \arrow[r,"\iota"'] &
 X/S_i^1 \arrow[r,"p"'] & X/K.
 \end{tikzcd}
\]
The Euler class $c_1$ of the Hopf bundle in the left column generates $H^2(\CP^{2^i};k)$. Since the fiber map $S_i^1\to K/H$ is an $n$-fold covering, we have
\[
 \iota^*p^*e=n\,c_1\ne0 \in H^2(\CP^{2^i};k),
\]
and hence $e\ne0$.

Consider the split short exact sequence
\[
 1\longrightarrow K/H\longrightarrow T/H\longrightarrow T/K\longrightarrow 1.
\]
Choose a section $L/H$, so that $T/H=(K/H)\times(L/H)$, which implies that $T/L\cong K/H$. Then we have the pullback square
\[
 \begin{tikzcd}[column sep=large,row sep=normal]
 X/H \arrow[r] \arrow[d,"\pi"'] & X/L \arrow[d]\\
 X/K \arrow[r,"q"'] & X/T,
 \end{tikzcd}
\]
and hence $e\in q^*H^2(X/T;k)$ by naturality.
\end{proof}

It remains to prove Lemma~\ref{lem:torus-euler-annihilator}.

\begin{proof}[Proof of Lemma~\ref{lem:torus-euler-annihilator}]
Consider the fiber bundle
\[
 T/K\longrightarrow X/K\xrightarrow{q}X/T,
\]
which induces the Serre spectral sequence
\[
 E_2^{s,t}=H^s(X/T;k)\otimes_k H^t(T/K;k)\ \Longrightarrow\ H^{s+t}(X/K;k),
\]
where
\[
 H^*(X/T;k)=H^*(\CP^2\times\cdots\times\CP^{2^r};k)
 \cong k[x_1,\ldots,x_r]/(x_i^{2^i+1}:1\leq i\leq r).
\]
Consider
\[
 E_\infty^{2,0}=\operatorname{coker}\bigl(d_2\colon H^1(T/K;k)\longrightarrow H^2(X/T;k)\bigr)
 =k\{x_1,\ldots,x_r\}/\im(d_2).
\]
Choose a basis $\{\bar x_i:i\in I\}$ of $E_\infty^{2,0}$ greedily from $\bar x_1,\ldots,\bar x_r$. Then for each $i\notin I$, we can choose $\alpha_i\in H^1(T/K;k)$ such that
\[
 d_2(\alpha_i)=x_i-y_i
\]
for some $y_i\in\operatorname{span}_k\{x_j:j\in I,\ j<i\}$, and $\{\alpha_i:i\notin I\}$ can be extended to a basis for $H^1(T/K;k)$ by adjoining a basis $\{\beta_1,\ldots,\beta_m\}$ for $\ker d_2$. Let $R=k[x_i:i\in I]/(x_i^{2^i+1}:i\in I)$ be a subalgebra of $E_2^{*,0}$. Then we have an isomorphism of differential graded $R$-algebras
\[
 (E_2,d_2)\cong
 \Lambda_R(\beta_1,\ldots,\beta_m)
 \otimes\bigotimes_{i\notin I}
 \left(R[x_i]/(x_i^{2^i+1})\otimes\Lambda_R(\alpha_i)\right).
\]

We first compute the homology of $A_i=R[x_i]/(x_i^{2^i+1})\otimes\Lambda_R(\alpha_i)$ for each $i\notin I$. Modulo the ideal $J_i=(x_j:j\in I,\ j<i)$ of $R$, $d_2(\alpha_i)\equiv x_i$, and so the homology is generated over $R/J_i$ by $1$ and $x_i^{2^i}\alpha_i$. Furthermore, let
\[
 \gamma_i=\bigl(x_i^{2^i}+x_i^{2^i-1}y_i+\cdots+y_i^{2^i}\bigr)\alpha_i.
\]
Then
\[
 d_2(\gamma_i)
 =\bigl(x_i^{2^i}+x_i^{2^i-1}y_i+\cdots+y_i^{2^i}\bigr)(x_i-y_i)
 =x_i^{2^i+1}-y_i^{2^i+1}=-y_i^{2^i+1}.
\]
Note that since $x_j^{2^j+1}=0$, we have $J_i^{2^i-1}=0$, and so $d_2(\gamma_i)=0$. Therefore $H^*(A_i)\cong\Lambda_R(\gamma_i)$.

By the K\"unneth theorem,
\[
 E_3\cong\Lambda_R\bigl(\beta_1,\ldots,\beta_m,\,\gamma_i\mathrel{:}i\notin I\bigr).
\]
Since all generators have $t$-degree $1$, the spectral sequence collapses at $E_3$ by degree reasons. Therefore, $R=q^*H^*(X/T;k)$, over which $H^*(X/K;k)$ is a free module.

By the hypothesis, $0\ne e\in R$. By freeness, it suffices to prove that $\Ann_R(e)\subseteq(e)$. Suppose $i$ is the largest index involved in $e$. Multiplying $e$ by a nonzero scalar if necessary, we may assume that $e=x_i-z$ for some $z\in J_i$. For any
\[
 \omega=\sum_{j=0}^{2^i}a_jx_i^j\in\Ann_R(e),
\]
where $a_j\in k[x_\ell:\ell\in I,\ \ell\ne i]/(x_\ell^{2^\ell+1}:\ell\in I,\ \ell\ne i)$, we have
\[
 \begin{aligned}
 0&=e\omega=(x_i-z)\sum_{j=0}^{2^i}a_jx_i^j\\
 &=-za_0+(a_0-za_1)x_i+\cdots+(a_{2^i-1}-za_{2^i})x_i^{2^i},
 \end{aligned}
\]
and so
\[
 a_j=za_{j+1}=z^{2^i-j}a_{2^i}.
\]
Then
\[
 \begin{alignedat}{2}
 \omega&=a_{2^i}\bigl(z^{2^i}+z^{2^i-1}x_i+\cdots+x_i^{2^i}\bigr)\\
 &\equiv(2^i+1)a_{2^i}z^{2^i}\\
 &\equiv0 &\quad&\bmod (e)=(x_i-z),
 \end{alignedat}
\]
where the last equality holds since $z^{2^i}\in J_i^{2^i}=0$. Therefore, $\omega\in(e)$, and so $\Ann_R(e)\subseteq(e)$.
\end{proof}

\begin{remark}
Let $r=1$ and consider $S^3$ with the free $S^1$-action. We claim that $\sigma\colon\Sigma S^3_+\to S^3_+$ is an explicit choice of the map $f$ constructed in Example~\ref{ex:S1} via~\eqref{eq:defoff}.

Consider the cofiber sequence
\[
 \Sigma S^1_+\xrightarrow{u}S^1_+\xrightarrow{i}S^3_+\xrightarrow{\delta}\Sigma^2 S^1_+.
\]
Since $\sigma\,\Sigma i=iu=0$, we can extend $\sigma$ along $\Sigma\delta$ to obtain $\tilde{u}\colon\Sigma^3 S^1_+\to S^3_+$ as in the commutative diagram
\[
 \begin{tikzcd}[column sep=large,row sep=large]
 \Sigma S^1_+ \arrow[r,"\Sigma i"] \arrow[d,"u"'] \arrow[dr,"0"'] &
 \Sigma S^3_+ \arrow[r,"\Sigma\delta"] \arrow[d,"\sigma"] &
 \Sigma^3 S^1_+ \arrow[dl,dashed,"\tilde{u}"] \\
 S^1_+ \arrow[r,"i"'] & S^3_+ \arrow[r,"\delta"'] & \Sigma^2 S^1_+ .
 \end{tikzcd}
\]
Then we have
\[
 \tr_{S^1_+}(\delta\tilde{u})=\tr_{S^1_+}(\tilde{u}\,\Sigma\delta)
 =\tr_{S^1_+}(\sigma)=2u,
\]
and so $\delta\tilde{u}=2\Sigma^2u$. Thus $\sigma$ is indeed a choice of $f$.

Example~\ref{ex:S1} shows that $96\sigma$ is a nonzero representation-orbit ghost. Following the proof of Theorem~\ref{thm:intro-torus}, we can instead construct a different nonzero ghost
\[
 \Sigma S^3_+\xrightarrow{\sigma}S^3_+\longrightarrow\sk_5 H\F_p\wedge S^3_+
\]
for every odd prime $p$.
\end{remark}

\begin{remark}
Let $r=2$, let $k$ be a field with $\cha k\ne2$, and consider $Y=S^3\times S^3$ instead of $X$. Then the conclusion of Lemma~\ref{lem:torus-homology-operations} fails for $i=1$, $H=\Delta S^1$, and $V=0$. Following the notation of the proof, we have $K=T$, and the Euler class of $\pi\colon Y/H\to Y/T$ is
\[
 e=x_1-x_2\in k[x_1,x_2]/(x_1^2,x_2^2)=H^*(Y/T;k).
\]
In particular, Lemma~\ref{lem:torus-euler-annihilator} fails since $x_1+x_2\in\Ann(e)\setminus(e)$. Then there exists a class $c\in H^3(Y/H;k)$ with $\pi_!(c)=x_1+x_2$, and so
\[
 \sigma_1^*(c)=\pi^*\pi_!(c)=\pi^*(x_1+x_2)\ne0
 \in k\{x_1,x_2\}/(x_1-x_2)=H^2(Y/H;k).
\]
This indicates that we cannot choose the dimensions of the spheres in $X$ arbitrarily.
\end{remark}

\section{The rational composition index}
\label{sec:rational}

Throughout this section, we work in the rational $G$-equivariant homotopy category $\Sp^G_\Q$. Recall that $\cI_{G,\Q}$ denotes the ideal of representation-orbit ghosts between finite rational $G$-spectra. Our goal in this section is to prove Theorem~\ref{thm:intro-rational}, which we restate here.

\begin{theorem}[Theorem~\ref{thm:intro-rational}]\label{thm:rational-bound}
Let $G$ be a compact Lie group of rank $r$. Then
\[
 \CompIndex_{\Q}(G)=r+1.
\]
Equivalently,
\begin{equation}\label{eq:rational-bound}
 \cI_{G, \Q}^{r+1}=0,\qquad \cI_{G, \Q}^r\ne0.
\end{equation}
\end{theorem}

In Section~\ref{sec:torusupperbound}, we first establish the upper bound $\cI_{T, \Q}^{r+1}=0$ for $T$ of rank $r$ using Greenlees' algebraic model of \cite{GreenleesTorusI}. Section~\ref{sec:generalupperbound} then promotes this upper bound to any compact Lie group of rank $r$. We prove that the bound for tori is sharp in Section~\ref{sec:torilowerbound}, which mainly follows from the construction in Section~\ref{sec:integral-torus}. Then, in Section~\ref{sec:generallowerbound}, we upgrade the existence of a nonzero composite of $r$ rational ghosts to general compact Lie groups. 

\subsection{The upper bound for tori}\label{sec:torusupperbound}

Recall that $D_G$ denotes the equivariant Spanier--Whitehead dual for finite $G$-spectra. We begin by reviewing some basics about Greenlees's rational equivariant model for a torus $T$. Recall that $\cA(T)$ denotes the abelian category of quasi-coherent extended sheaves of graded modules over a structure sheaf on the closed subgroups of $T$ \cite[Section~3]{GreenleesTorusI}.
There is a homology functor
\[
 \pi_*^{\cA(T)}\colon\Sp^T_{\Q}\longrightarrow\cA(T)
\]
such that, for any rational $T$-spectra $X$ and $Y$, there is a natural, strongly convergent Adams spectral sequence \cite[Theorem~1.1]{GreenleesTorusI}
\begin{equation}\label{eq:torusass}
    E_2^{s,t}=\Ext_{\cA(T)}^{s,t}
 \bigl(\pi_*^{\cA(T)}(X),\pi_*^{\cA(T)}(Y)\bigr)
 \Longrightarrow [\Sigma^{t-s}X,Y]^T.
\end{equation}
In particular, a map has Adams filtration at least $1$ precisely when $\pi_*^{\cA(T)}$ takes it to zero.

For a finite rational $T$-spectrum $Z$ and any closed subgroup $H\leq T$, by \cite[Proposition~11.5]{GreenleesToralSupport}, we have an explicit identification with Borel cohomology
\begin{equation}\label{eq:greenlees-borel-comparison}
 \pi_*^{\cA(T)}(D_TZ)(H)\cong H^{-*}_{T/H}(\Phi^H Z;\Q).
\end{equation}

\begin{lemma}\label{lem:torus-dual-ghost}
Let $T$ be a torus, and let $f\colon X\to Y$ be a representation-orbit ghost between finite rational $T$-spectra. Then 
\[\pi_*^{\cA(T)}(D_Tf)=0,\]
and consequently, $D_Tf$ has Adams filtration at least $1$ in \eqref{eq:torusass}.
\end{lemma}
\begin{proof}
By Proposition~\ref{prop:geometric-colimit}, for any closed subgroup $H\leq T$, $\Phi^H f$ is a representation-orbit ghost. By Proposition~\ref{prop:rational-borel} and
\eqref{eq:greenlees-borel-comparison},
\[\pi_*^{\cA(T)}(D_Tf)(H)=0\] 
for any $H$. Therefore, $\pi_*^{\cA(T)}(D_Tf)=0$.
\end{proof}

\begin{proposition}\label{prop:rational-torus-upper}
If $T$ is a torus of rank $r$, then $\cI_{T, \Q}^{r+1}=0$.
\end{proposition}
\begin{proof}
By \cite[Theorem~4.1]{GreenleesTorusII}, the injective dimension of $\cA(T)$ is $r$, so every map of Adams filtration larger than $r$ in \eqref{eq:torusass} is null. By Lemma~\ref{lem:torus-dual-ghost}, if $f$ is a ghost, then $D_T f$ has Adams filtration at least $1$. Therefore, the dual of any composite of $r+1$ ghosts must be null. Dualizing back, we have every composite of $r+1$ ghosts must be trivial, which gives $\cI_{T, \Q}^{r+1}=0$.
\end{proof}

\subsection{The general upper bound}\label{sec:generalupperbound}
In this subsection, we first extend the upper bound for tori to compact abelian groups in Proposition~\ref{prop:abelian-upper}, and then prove a detection lemma in Proposition~\ref{prop:rationalgerm}, from which the upper bound for general compact Lie groups will immediately follow.

Recall that any compact abelian Lie group $A$ is of the form $A\cong T\times D$ for some torus $T$ and some abelian finite group $D$. Let $q: A\to D$ denote the natural projection. We first extend the upper bound for tori in Section~\ref{sec:torusupperbound} to $A=T\times D$.

\begin{proposition}\label{prop:abelian-upper}
If $A$ is a compact abelian Lie group of rank $r$, then $\cI_{A,\Q}^{r+1}=0$.
\end{proposition}

Fix $c:=f_{r+1}\circ \cdots \circ f_1: X_0\to X_{r+1}$, where $f_i\colon X_{i-1}\to X_i$ are ghosts between finite rational $A$-spectra. To prove Proposition~\ref{prop:abelian-upper}, we need the following reduction.

\begin{lemma}\label{lem:reductiontoT*E}
For any $E\leq D$, consider the idempotent $e_E'\in A(D)_\Q$ that satisfies 
\[\phi^H(e_E')=\begin{cases}
    1, \quad \mathrm{if}\ H=E,\\
    0, \quad \mathrm{if}\ H\neq E.
\end{cases}\]
Let $e_E:=\Inf_D^{A}e_E' \in A(A)_\Q$. Given any $c: X\to Y$ in $\Sp^{A}_\Q$, if 
\[\Res^{A}_{T\times E}(e_E \cdot c)=0\]
for any $E\leq D$, then $c=0$.
\end{lemma}
\begin{proof}
By the characterization of $e_E'$, we have
\[\phi^H(e_E)=\begin{cases}
    1, \quad \mathrm{if}\ q(H)=E,\\
    0, \quad \mathrm{if}\ q(H)\neq E,
\end{cases}\]
and $\sum_{E\leq D}e_E=1$ by the rational mark isomorphism
\cite[Section~6.C]{GreenleesBalmer}. If $\Res_{T\times E}^{A}(e_Ec)=0$, the projection formula gives
\[(A/T\times E)_+\wedge e_Ec=\Ind_{T\times E}^{A} \Res_{T\times E}^{A}(e_Ec)=0.\] 
The composite
\[X \xrightarrow{\tr} (A/T\times E)_+ \wedge X \xrightarrow{(A/T\times E)_+\wedge e_Ec}(A/T\times E)_+\wedge Y \xrightarrow{r}Y\]
is just $[A/T\times E]\cdot e_Ec$, which is therefore $0$. Moreover,
\[[A/T\times E]\cdot e_Ec=[D:E]\cdot e_Ec=0\]
and $[D:E]$ is invertible in $\Q$, so $e_Ec=0$. We have
\begin{align*}
    c&=(\sum_{E\leq D}e_E)\cdot c\\
    &=\sum_{E\leq D}(e_Ec)=0.
\end{align*}
\end{proof}

Therefore, it is enough to show that $\Res^{A}_{T\times E}(e_E\cdot c)$ is null for any $E\leq D$. Abusing notation, let $f_i: X_{i-1}\to X_i$ denote the $T\times E$-equivariant map 
\[\Res^{A}_{T\times E}(e_E f_i): \Res^{A}_{T\times E}(e_EX_{i-1})\to \Res^{A}_{T\times E}(e_E X_i)\]
and $c$ is the composite of $f_i$'s.

\begin{proof}[Proof of Proposition~\ref{prop:abelian-upper}]
Suppose the finite abelian group $E$ can be embedded in a torus $T'=(S^1)^{\times s}$ of rank $s$. Then $T\times T'$ is a torus of rank $r+s$. Consider the induction $\Ind_{T\times E}^{T\times T'}$. Since
\[\Phi^H \Ind_{T\times E}^{T\times T'} X \simeq \begin{cases}
    \Ind_{(T\times E)/H}^{(T\times T')/H}\Phi^H X, \quad &\mathrm{if}\ H\leq T\times E\\
    0, \quad &\mathrm{if}\ H\nleq T\times E,
\end{cases}\]
then if $H\leq T\times E$,
\[(\Phi^H \Ind_{T\times E}^{T\times T'}X)_{h(T\times T'/H)}\simeq(\Phi^H X)_{h(T\times E/H)}.\]
By Proposition~\ref{prop:geometric-colimit}, $\Phi^Hf_i$ is a representation-orbit ghost. Thus, Proposition~\ref{prop:rational-borel} implies $\Ind_{T\times E}^{T\times T'} f_i$ induces zero on Borel cohomology.
Consequently by \eqref{eq:greenlees-borel-comparison}, $\pi_*^{\cA(T\times T')}(D_{T\times T'} \Ind_{T\times E}^{T\times T'} f_i)=0$, and $D_{T\times T'} \Ind_{T\times E}^{T\times T'} f_i$ has Adams filtration at least $1$.

We next consider the following construction based on the distinguished classes in Section~\ref{sec:prelim}. For a finite $T\times T'$-spectrum $Y$, define
\[
 u_j^Y\colon\Sigma Y
 \xrightarrow{u}(S^1)_+\wedge Y
 \to Y,
\]
where $u\in \pi_1S^1_+$ is top-cell section in \eqref{eq:defofu}, and the latter map is the action on $Y$ by the $j$-th circle in $T'$. Since $T\times T'$ acts trivially on $S^1_+$, the latter map is $T\times T'$-equivariant. We claim that $(\Phi^Hu_j^Y)_{h(T\times T'/H)}=0$ for any $H\leq T\times T'$. Indeed, consider $\chi_j: S^1\hookrightarrow T'\hookrightarrow T\times T' \twoheadrightarrow T\times T'/H$ where the first map is inclusion of the $j$-th circle, then $\Phi^Hu_j^Y$ is equal to the composite
\[\Sigma \Phi^HY \xrightarrow{u} S^1_+ \wedge \Phi^H Y \xrightarrow{\chi_j}(T\times T'/H)_+\wedge \Phi^H Y\to \Phi^H Y\]
where the last map is the action map of $T\times T'/H$ on $\Phi^H Y$. After taking homotopy orbits, the last action map can be identified with the induced map of the augmentation map $\eps_{T\times T'/H}: T\times T'/H_+\to S^0$. Therefore, we have
\[(\Phi^Hu_j^Y)_{h(T\times T'/H)}=(\eps_{T\times T'/H}\circ \chi_j \circ u)\wedge\id_{(\Phi^H Y)_{h(T\times T'/H)}}.\]
Since $\eps_{T\times T'/H}\circ \chi_j$ is just the augmentation map $\eps: S^1_+\to S^0$ considered in Section~\ref{sec:prelim}, by Proposition~\ref{prop:top-cell}, 
\[(\Phi^Hu_j^Y)_{h(T\times T'/H)}=\eps_{T\times T'/H}\circ \chi_j \circ u=\eps u=0,\]
and therefore by \eqref{eq:greenlees-borel-comparison}, $\pi_*^{\cA(T\times T')}(D_{T\times T'}u_j^Y)=0$, and $D_{T\times T'}u_j^Y$ has Adams filtration at least $1$ as well.

Let $\mathbf u(Y)\colon\Sigma^sY\to Y$ be the composite 
\[\Sigma^sY\xrightarrow{u_1^Y}\Sigma^{s-1}Y\xrightarrow{u_2^Y}\cdots \xrightarrow{u_{s-1}^Y}\Sigma Y\xrightarrow{u_s^Y}Y.\]
The previous discussion has shown that the dual of
\[
    \theta=\mathbf u(\Ind_{T\times E}^{T\times T'}X_{r+1})\circ \Ind_{T\times E}^{T\times T'}(c)
 \colon\Sigma^s \Ind_{T\times E}^{T\times T'}X_0\longrightarrow \Ind_{T\times E}^{T\times T'} X_{r+1}
\]
has Adams filtration at least $r+s+1$. As the injective dimension of $\cA(T\times T')$ is $r+s$ \cite[Theorem~4.1]{GreenleesTorusII}, 
\begin{equation}\label{eq:nullcompos}
\theta=\mathbf u(\Ind_{T\times E}^{T\times T'}X_{r+1})\circ \Ind_{T\times E}^{T\times T'}(c)=0.
\end{equation}

It remains to show that $c=0$. For each $X_i$, consider the natural projection map
\[p_{X_i}: T_+'\wedge X_i \to T_+'\wedge_E X_i=\Res^{T\times T'}_{T\times E}\Ind^{T\times T'}_{T\times E} X_i.\]
We claim that $p_{X_i}$ is a rational $T\times E$-equivalence,
where $T'_+$ on the left has trivial $T\times E$-action.
Indeed, for any closed subgroup $H\leq T\times E$, $\Phi^H(p_{X_i})$ identifies with the projection $T'_+\wedge\Phi^H X_i\to T'_+\wedge_E\Phi^H X_i$. If $q(H)\neq E$, the idempotent $e_E$ ensures both sides are contractible. Otherwise, $(T\times E)/H$ is connected since the natural map $T\to (T\times E)/H$ is surjective. Hence $E$ acts trivially on the rational homology of both $\Phi^H X_i$ and $T'$. Since $E$ is finite and acts freely on $T'$, the projection induces an isomorphism
\[H_*(T'_+\wedge\Phi^H X_i;\Q)\xrightarrow{(\Phi^H p_{X_i})_*} H_*(T'_+\wedge_E\Phi^H X_i;\Q) \cong H_*(T'_+\wedge\Phi^H X_i;\Q)_E.\]
Since geometric fixed points detect equivalences, $p_{X_i}$ must be a rational equivalence. Note that since $p_{X_i}$ is natural in $X_i$ and commutes with translation by $T'$, we have a commutative diagram
\[
\begin{tikzcd}[column sep=7em, row sep=3em]
  \Sigma^s(T'_+\wedge X_0)
    \arrow[r, "\mathbf{u}(T'_+)\wedge \Res_{T\times E}^{A}(e_E c).
"]
    \arrow[d, "p_{X_0}"']
    & T'_+\wedge X_{r+1}
      \arrow[d, "p_{X_{r+1}}"] \\
  \Sigma^s\Res_{T\times E}^{T\times T'} \Ind_{T\times E}^{T\times T'} X_0
    \arrow[r, "\Res_{T\times E}^{T\times T'}\theta=0"']
    & \Res_{T\times E}^{T\times T'} \Ind_{T\times E}^{T\times T'} X_{r+1}.
\end{tikzcd}
\]
which shows that
\[
  \mathbf u(T'_+)\wedge\Res_{T\times E}^{A}(e_Ec) \colon \Sigma^s T'_+\wedge X_0\longrightarrow T'_+\wedge X_{r+1},
\]
is null. Moreover, by Proposition~\ref{prop:top-cell}, the construction of $\mathbf{u}(T_+')$ gives
\[\id_{S^s}=S^s \xrightarrow{\iota_{T_+'}} \Sigma^s T_+' \xrightarrow{\mathbf{u}(T_+')}T_+' \xrightarrow{\Sigma^s D(\iota_{T_+}')} S^s \]
where $\iota_{T_+'}$ is the inclusion of bottom cell and $D(\iota_{T_+}')$ is the projection of the top cell of $T_+'$, as discussed in Section~\ref{sec:prelim}. Therefore, $\Res_{T\times E}^{A}(e_Ec)$ is the composite
\[\Sigma^s X_0 \xrightarrow{\iota_{T_+'}} \Sigma^s T_+'\wedge X_0 \xrightarrow{u(T'_+)\wedge\Res_{T\times E}^{A}(e_Ec)}T_+'\wedge X_{r+1} \xrightarrow{\Sigma^s D(\iota_{T_+}')} \Sigma^sX_{r+1}\]
which is null for every $E\leq D$. By Lemma~\ref{lem:reductiontoT*E}, $c=0$.
\end{proof}

\begin{remark}
It might be generally believed among experts that, similar to the torus case, there should be an algebraic model for compact abelian Lie groups with the same injective dimension as the rank. Such a model could provide a shorter proof of Proposition~\ref{prop:abelian-upper} by using a similar Adams filtration argument in Section~\ref{sec:torusupperbound}.
\end{remark}

To prove the upper bound for general compact Lie groups, we need the following setup from \cite{BGH} and \cite{FauskOliver}.

Let $(L)$ denote the conjugacy class of $L$ and let $\Sub(G)/G$ be the space of conjugacy classes of closed subgroups of $G$. Let
\[
 \Phi G= \{(L)\in\Sub(G)/G\mid W_GL\text{ is finite}\}
\]
denote the closed subspace of conjugacy classes of closed subgroups with finite Weyl group $W_GL=N_GL/L$. In particular, $\Phi G$ is compact, Hausdorff, and
totally disconnected \cite[Proposition~4.1 and Section~6, p.~59]{BGH}.

Following \cite[Section~6, p.~59]{BGH}, an inclusion $H\leq L$ is \emph{cotoral} if $H$ is normal in $L$ and $L/H$ is a torus. Let $\omega_G(H)$ denote the maximal cotoral extension of $H$, which is unique up to conjugacy. Equivalently, for a closed subgroup $H\leq G$, define
\[\omega_G: \Sub(G)\to \Phi G\]
by $\omega_G(H):=(K)$ if $H\leq K\leq N_GH$ satisfies $K/H$ is a maximal torus of $W_GH$. The assignment
\[
 \Sub(G)/G\longrightarrow\Phi G, \qquad (H)\longmapsto \omega_G(H)
\]
is a continuous retraction. In particular, there is a partition
\[
\Sub(G)/G=\bigsqcup_{(L)\in\Phi G} \bigl\{(H)\in\Sub(G)/G\mid \omega_G(H)=(L)\bigr\}.
\]
Moreover, $\omega_G(H)=HT_H$, where $T_H$ is a maximal torus of $C_G(H)$ \cite[Lemma~2.2]{FauskOliver}. 

For any clopen subset $U\subseteq\Phi G$, there is an associated idempotent $e_U\in A(G)_{\Q}$ \cite[Section~6.C]{GreenleesBalmer} with
\[
 \phi^H(e_U)=\begin{cases}
  1,&\omega_G(H)\in U,\\
  0,&\omega_G(H)\notin U.
 \end{cases}
\]

For any $L\in \Sub(G)$, let $\overline{[L,L]}$ denote the closed subgroup generated by the commutators in $L$.

\begin{proposition}\label{prop:rationalgerm}
Consider the functor
\[
 \Phi^{\overline{[L,L]}}\Res_L^G \colon\Sp^G_\Q\longrightarrow\Sp^{L/\overline{[L,L]}}_{\Q}.
\] 
Given a map $f\colon X\to Y$ between finite rational $G$-spectra, if
\[
 \Phi^{\overline{[L,L]}}\Res_L^G(f)=0
\]
for any $(L)\in \Phi G$, then $f=0$.
\end{proposition}

To prove Proposition~\ref{prop:rationalgerm}, we borrow a construction from \cite[Lemma~10.1]{GreenleesFiniteWeylBlocks}. Define the stalk at $(L)$ for a rational $G$-spectrum $Z$ to be
\[\hocolim_{U\ni(L)}e_UZ,\]
where $U$ is taken over the clopen neighborhoods of $(L)$. For any $V\subset U$, since $e_V \cdot e_U=e_V$, there is a natural projection $e_U Z \to e_VZ$. As $e_{\Phi G}Z=Z$, we have a natural map $\eta_Z\colon Z\to\hocolim_{U\ni(L)}e_UZ$. Moreover, as $e_U$ is a characteristic function of $U$, there are underlying equivalences
\begin{equation}\label{eq:rational-germ-fixed-points}
 \Phi^H(\hocolim_{U\ni(L)}e_UZ)\simeq_e \begin{cases}
  \Phi^H Z,&\omega_G(H)=(L),\\
  0,&\omega_G(H)\ne(L).
 \end{cases}
\end{equation}
The proof of Proposition~\ref{prop:rationalgerm} then follows from the following three lemmas. 

\begin{lemma}\label{lem:removegeofix}
For any $(L)\in \Phi G$, 
\[
 \Phi^{\overline{[L,L]}}\Res_L^G(f)=0 \implies \Res_L^G(\hocolim_{U\ni(L)}e_Uf)=0
\]
\end{lemma}

\begin{lemma}\label{lem:removeres}
For any $(L) \in \Phi G$, and any $g: X\to Y$ a rational $G$-map,
\[G/L_+\wedge g =0 \implies \hocolim_{U\ni(L)}e_U(g)=0\]
\end{lemma}

\begin{lemma}\label{lem:removegerm}
If $\hocolim_{U\ni(L)}e_U f=0$ for any $(L)\in \Phi G$, then
\[f=0.\]
\end{lemma}

\begin{proof}[Proof of Proposition~\ref{prop:rationalgerm}]
    Lemma~\ref{lem:removegeofix} implies that $\Res_L^G(\hocolim_{U\ni(L)}e_Uf)=0$. By the projection formula, 
    \[\Ind^G_L\Res_L^G(\hocolim_{U\ni(L)}e_Uf)=G/L_+ \wedge \hocolim_{U\ni(L)}e_Uf=0.\]
    By Lemma~\ref{lem:removeres}, 
    \[\hocolim_{U\ni(L)}e_U  f=0.\]
    Since this holds for any $(L)\in \Phi G$, Lemma~\ref{lem:removegerm} then gives $f=0$.
\end{proof}

We need to prove the three lemmas.

\begin{proof}[Proof of Lemma~\ref{lem:removegeofix}]
We first show that for $H\leq L$,
\begin{equation}\label{eq:rational-germ-cotoral}
\omega_G(H)=(L)
 \quad\Longrightarrow\quad \overline{[L,L]}\leq H.
\end{equation}
Since $HT_H=\omega_G(H)$ if $T_H$ is a maximal torus of $C_G(H)$, we have $gLg^{-1}=H T_H$ for some $g\in G$.
Since $T_H$ is central in $H T_H$ and $H\leq L$, we have
\[
  g\overline{[L,L]}g^{-1}
  =\overline{[HT_H,HT_H]}=\overline{[H,H]}\leq\overline{[L,L]}.
\]
Thus, $\overline{[L,L]}$ and $\overline{[H,H]}$ are conjugate subgroups of $\overline{[L,L]}$, which happens only if $\overline{[L,L]}=\overline{[H,H]}\leq H$.

As
\[
\hocolim_{U\ni(L)}e_UZ\simeq(\hocolim_{U\ni(L)}e_US^0_{\Q})\wedge Z,
\]
$\Phi^{\overline{[L,L]}}\Res_L^G(f)=0$ implies
\[
 \Phi^{\overline{[L,L]}}\Res_L^G\hocolim_{U\ni(L)}e_U(f)=0.
\]
By Proposition~\ref{prop:equivofcat}, there is an equivalence of categories
\[
 \Phi^{\overline{[L,L]}}\colon \{X \in \Sp^L_\Q \mid \Phi^HX \simeq_e 0 \text{ if } \overline{[L,L]} \not\leq H\} \overset{\simeq}{\longrightarrow}\Sp^{L/\overline{[L,L]}}_\Q.
\] 
By \eqref{eq:rational-germ-fixed-points} and
\eqref{eq:rational-germ-cotoral}, the geometric fixed point $\Phi^H$ of $\Res_L^G\hocolim_{U\ni(L)}e_UX$ and $\Res_L^G\hocolim_{U\ni(L)}e_UY$ is trivial if $\overline{[L,L]} \nleq H$, which implies $\Res_L^G\hocolim_{U\ni(L)}e_U f$ does lie in the category on the left. Therefore, the equivalence implies
\[
 \Res_L^G\hocolim_{U\ni(L)}e_U(f)=0.
\]
\end{proof}

\begin{proof}[Proof of Lemma~\ref{lem:removeres}]
By \cite[Section~16]{FauskSurvey}, the equivariant Euler characteristic $\chi_G(G/L)\in A(G)_\Q$ factors as
\[
 \chi_G(G/L)\colon S^0_\Q\xrightarrow{\tr}(G/L_+)_\Q\xrightarrow{\eps}S^0_\Q
\]
via the transfer and restriction map. The mark of $\chi_G(G/L)$ satisfies
\[ \phi^L\bigl(\chi_G(G/L)\bigr)=\chi\bigl((G/L)^L\bigr)=|W_GL|>0.\]
The composite
\[X\xrightarrow{\tr} G/L_+\wedge X \xrightarrow{G/L_+\wedge g} G/L_+\wedge Y\xrightarrow{\eps} Y \]
is $\chi_G(G/L)g$, which is $0$ by assumption. The rational Burnside ring can be identified with
\[A(G)_\Q=C(\Phi G, \Q)\]
where $C(\Phi G, \Q)$ is the continuous functions out of $\Phi G$. Therefore, the mark function is locally constant, so for some small clopen neighborhood $U_0$ of $(L)$, \[e_{U_0}\chi_G(G/L)=|W_GL| \cdot e_{U_0}.\]
Consequently 
\[0=\chi_G(G/L)\cdot \hocolim_{U\ni(L)}e_U(g)=|W_GL| \cdot \hocolim_{U\ni(L)}e_U(g).\]
Since $|W_GL|$ is invertible, we have $\hocolim_{U\ni(L)}e_U(g)=0$.
\end{proof}

\begin{proof}[Proof of Lemma~\ref{lem:removegerm}]
For each $(L)\in \Phi G$, consider the commutative diagram
\[\begin{tikzcd}[column sep=8em]
X \arrow[r, "f"] \arrow[d, "\eta_X"']                        & Y \arrow[d, "\eta_Y"]  \\
\hocolim_{U\ni(L)}e_UX \arrow[r, "\hocolim_{U\ni(L)}e_U(f)"] & \hocolim_{U\ni(L)}e_UY.
\end{tikzcd}\]
Since $\hocolim_{U\ni(L)}e_U(f)=0$, we have $\eta_Y f=0$. Since $X$ is finite, 
\[[X,\hocolim_{U\ni(L)}e_UY]^G \cong\colim_{U\ni(L)}[X,e_UY]^G. \]
Thus, there exists some clopen neighborhood $U_L$ of $(L)$ such that $e_{U_L}f: X\xrightarrow{f}Y\to e_{U_L}Y$ is trivial. Thus $\{U_L\}_{(L)\in \Phi G}$ is an open cover of the compact space $\Phi G$, so there is a finite subcover $\{U_i\}_{i=1}^n$ which can be assumed to be disjoint. Then $\sum_{i=1}^n e_{U_i}=1$, and we have
\begin{align*}
    f&=(\sum_{i=1}^n e_{U_i}) \cdot f\\
    &=\sum_{i=1}^n (e_{U_i}f)
    =0.
\end{align*}
\end{proof}

\begin{theorem}\label{thm:rational-general-upper}
If $G$ is a compact Lie group of rank $r$, then $\cI_{G, \Q}^{r+1}=0$.
\end{theorem}
\begin{proof}
Given any $f$ a composite of $r+1$ ghosts between finite rational $G$-spectra, by Proposition~\ref{prop:geometric-colimit}, 
\[
 \Phi^{\overline{[L,L]}}\Res_L^G(f)
\]
is a composite of $r+1$ ghosts between finite rational $L/\overline{[L, L]}$-spectra for any $(L)\in\Phi G$. Since a maximal torus of $L^\circ$ maps onto $(L/\overline{[L,L]})^\circ$, we have 
\[\rank L/\overline{[L,L]}\leq\rank L\leq\rank G.\] 
Since $L/\overline{[L,L]}$ is abelian, by Proposition~\ref{prop:abelian-upper}, $\Phi^{\overline{[L,L]}}\Res_L^G(f)=0$ for any $(L)\in\Phi G$. Proposition~\ref{prop:rationalgerm} then implies $f=0$.
\end{proof}

\begin{remark}
Though in Section~\ref{sec:long} we have constructed arbitrarily long composites of integral ghosts for non-tori, they are all $p$-torsion maps, so they must vanish after rationalization.
\end{remark}

\subsection{Lower bound for tori}\label{sec:torilowerbound}
The lower bound for tori follows from the construction in Section~\ref{sec:integral-torus}, before smashing with the finite skeleta of $H\F_2$.

\begin{proposition}\label{prop:rational-torus-sharp}
If $T$ is a torus of rank $r>0$, then there exists a nonzero composite of $r$ ghosts between finite rational $T$-spectra.
\end{proposition}
\begin{proof}
Consider the free $T$-space $X=\prod_{i=1}^r S^{2^{i+1}+1}$ of~\eqref{eq:torus-hopf-product}, with the $i$th coordinate circle $S^1$ in $T$ acting by scalar multiplication on the $i$th sphere. Since $X$ is a finite free $T$-CW complex, $(\Sigma^\infty_+X)_{\Q}$ is a finite free rational $T$-spectrum.

For any closed subgroup $H\leq T$ and $V\in RO(H)$, by Lemma~\ref{lem:torus-homology-operations} with $k=\Q$, we have
\[
  H\Q\wedge\bigl(S^{-V}\wedge\Res_H^T\sigma_i\bigr)^H=0.
\]
Therefore, each $(\sigma_i)_{\Q}$ is a representation-orbit ghost.

Let $c\colon\Sigma^r\Sigma^\infty_+X\to\Sigma^\infty_+X$ be the composite in~\eqref{eq:torus-action-composite}. By
Lemma~\ref{lem:torus-module-trace},
\begin{equation}\label{eq:trace}
   \tr_{H\Q\wedge T_+}(H\Q\wedge c) =\left(\prod_{i=1}^r(2^i+1)\right) h_{\Q}(u_r)\cdots h_{\Q}(u_1)
\end{equation}
in $H_r(T;\Q),$ where $h_{\Q}$ is the rational Hurewicz map. By Remark~\ref{rmk:trace}, each $h_{\Q}(u_i)$ is the fundamental class of the $i$th coordinate circle, and their product is a generator of $H_r(T;\Q)$, so the trace in \eqref{eq:trace} is nonzero. Thus $c_{\Q}\ne 0$.
\end{proof}

\subsection{The general lower bound}\label{sec:generallowerbound}
Suppose $G$ is a positive dimensional compact Lie group that is not a torus. Following the construction in Section~\ref{sec:long}, choose a maximal torus $T\leq G$ and the finite subgroup $T_q\leq T$. By Lemma~\ref{lem:normalizerTq},
\[
 C_G(T_q)^\circ=T,\qquad N_G(T_q)=N_G(T),
\]
the Weyl group $W_GT=N_G(T)/T$ is finite, and the quotient $T/T_q$ is a torus of rank equal to $\rank G$.

By Proposition~\ref{prop:equivofcat}, there is an equivalence of categories
\[
 \Phi^{T_q}\colon \{X\in\Sp^T_{\Q}\mid \Phi^K X\simeq_e 0
    \text{ if } T_q\nleq K\}
 \xrightarrow{\ \simeq\ }\Sp^{T/T_q}_{\Q}.
\]
Write $(\Phi^{T_q})^{-1}$ for the inverse equivalence. In particular, we have an adjunction
\begin{equation}\label{eq:rational-normal-adjunction}
 \Map_T(X,(\Phi^{T_q})^{-1}Y)
   \simeq\Map_{T/T_q}(\Phi^{T_q} X,Y).
\end{equation}

\begin{lemma}\label{lem:rational-finite-transport}
Consider the functor
\[ \Ind_T^G(\Phi^{T_q})^{-1} \colon\Sp^{T/T_q}_{\Q}\longrightarrow\Sp^G_{\Q}.\]
\begin{enumerate}
    \item It is faithful.
    \item It preserves representation-orbit ghosts.
    \item For any finite rational $T/T_q$-spectrum $Z$ with $\Phi^K Z\simeq_e 0$ for any nontrivial closed $K\leq T/T_q$, $\Ind_T^G(\Phi^{T_q})^{-1}Z$ is a finite rational $G$-spectrum.
\end{enumerate}
\end{lemma}
\begin{proof}
~\begin{enumerate}
\item First, we show that \[(G/T)^{T_q}=N_G(T)/T.\] If $gT$ is fixed by $T_q$, then the torus $gTg^{-1}$ contains $T_q$ and hence lies in $C_G(T_q)^\circ=T$. Since $gTg^{-1}$ and $T$ have the same dimension, they are equal. Conversely, $g\in N_G(T)$ implies $g^{-1}T_q g\leq T$ immediately.

A similar argument to that of Lemma~\ref{lem:induction-detection} therefore gives, for every $T$-spectrum $Y$,
\begin{equation}\label{eq:rational-toral-recovery}
(N_G(T)/T_q)_+ \wedge_{T/T_q} \Phi^{T_q}Y\simeq \Phi^{T_q}\Res^G_{N_G(T)}\Ind_T^G Y.
\end{equation}
Now let $Z$ be a rational $T/T_q$-spectrum and take $Y=(\Phi^{T_q})^{-1}Z$. After restriction to $T/T_q$, the left hand side of \eqref{eq:rational-toral-recovery} splits as a wedge sum indexed over $N_G(T)/T$. The summand over the identity coset is $Z$ itself. Therefore, we could recover $Z$ from the induction to $G$. This gives faithfulness.

\item Let $f\colon X\to Y$ be a representation-orbit ghost of rational $T/T_q$-spectra, and fix a closed subgroup $H\leq G$ and $V\in RO(H)$. To show that $\Ind_T^G(\Phi^{T_q})^{-1}f$ induces zero on $\pi_V^H$, we express its source and target as products of homotopy groups for subgroups of $T/T_q$.

Put $L=T_{eT}(G/T)$, the tangent space of $G/T$ at the identity $eT$. For $Z=X$ or $Y$, there are natural isomorphisms
    \begin{align*}
\pi_V^H\bigl(\Res_H^G\Ind_T^G(\Phi^{T_q})^{-1}Z\bigr) &\cong \bigl[G_+\wedge_H S^V,\Ind_T^G(\Phi^{T_q})^{-1}Z\bigr]^G\\ &\cong \bigl[S^{-L}\wedge\Res_T^G(G_+\wedge_H S^V),(\Phi^{T_q})^{-1}Z\bigr]^T\\
&\cong \Bigl[\Phi^{T_q}\bigl(S^{-L}\wedge\Res_T^G(G_+\wedge_H S^V)\bigr),Z\Bigr]^{T/T_q}, 
    \end{align*}
where the first isomorphism follows by induction--restriction adjunction, the second follows from the Wirthm\"uller isomorphism \cite[Theorem~1.1]{MayWirth}, and the last is \eqref{eq:rational-normal-adjunction}. To compute the last line, since $(G/T)^{T_q}=N_G(T)/T$ is a finite set, $L^{T_q}\cong T_{eT}\big((G/T)^{T_q}\big)=0$. Hence $\Phi^{T_q}S^{-L}\simeq S^{-L^{T_q}}=S^0$. It remains to identify $\Phi^{T_q}\Res_T^G(G_+\wedge_H S^V)$.

By \cite[Remark~A.2]{BGH}, $(G/H)^{T_q}$ is a finite disjoint union of $N_G(T_q)$-orbits. Since $N_G(T_q)=N_G(T)$ and $N_G(T)/T$ is finite, each is a finite union of $T$-orbits. We may write
\[(G/H)^{T_q}\cong\coprod_{i=1}^m T/K_i\]
where $K_i=T\cap g_iHg_i^{-1}\supseteq T_q$ for some $g_iH \in G/H$. Let $V_i$ be the pullback of $V$ along $K_i\to H$, $k\mapsto g_i^{-1}kg_i$. By the fixed-point formula for induction in \cite[p.~73]{BGH}, we have
\[ \Phi^{T_q}\Res_T^G(G_+\wedge_H S^V) \simeq \bigvee_{i=1}^m (T/T_q)_+\wedge_{K_i/T_q} S^{V_i^{T_q}}.\]
Consequently,
\begin{equation}\label{eq:toral-induced-tests}
 \pi_V^H\bigl(\Res_H^G\Ind_T^G(\Phi^{T_q})^{-1}Z\bigr) \cong \prod_{i=1}^m \pi_{V_i^{T_q}}^{K_i/T_q} \bigl(\Res_{K_i/T_q}^{T/T_q}Z\bigr).
\end{equation}
Thus, if $f: X\to Y$ is a $T/T_q$-equivariant ghost, the induced map on the right side is $0$, so \eqref{eq:toral-induced-tests} implies that $\Ind^G_T(\Phi^{T_q})^{-1}(f)$ is a $G$-equivariant ghost. 

    \item  Let $e\in A(T_q)_{\Q}$ be the idempotent whose mark is
    \[\phi^H(e)=\begin{cases}
        1 \quad &\mathrm{if}\ H=T_q\\
        0 \quad &\mathrm{if}\ H\neq T_q.\\
    \end{cases}\]
    Thus $\Phi^H(\Ind_{T_q}^T(eS^0_{\Q}))\simeq_e 0$ if $T_q\nleq H$, and $\Phi^{T_q}(\Ind_{T_q}^T(eS^0_{\Q}))\simeq ((T/T_q)_+)_{\Q}$. Therefore,
    \[ (\Phi^{T_q})^{-1}((T/T_q)_+)_{\Q}\simeq \Ind_{T_q}^T(eS^0_{\Q}),\]
    and further inducting to $G$ gives
    \[\Ind_T^G(\Phi^{T_q})^{-1}(((T/T_q)_+)_{\Q}) \simeq \Ind_{T_q}^G(eS^0_{\Q}),\]
    which is a retract of the finite spectrum $((G/T_q)_+)_{\Q}$. By \cite[Section~3]{GreenleesBalmer}, the localizing subcategory generated by $(((T/T_q)_+)_{\Q})$ exactly consists of those $T/T_q$-spectra $Z$ with $\Phi^K Z\simeq 0$ for any nontrivial $K\leq T/T_q$. Since $Z$ is finite, it belongs to the thick subcategory generated by $((T/T_q)_+)_{\Q}$. Since $\Ind_T^G(\Phi^{T_q})^{-1}$ is exact and preserves retracts, it takes a finite $Z$ to some finite rational $G$-spectrum as well.
\end{enumerate}
\end{proof}

\begin{theorem}\label{thm:rational-general-lower}
If $G$ is a compact Lie group of rank $r>0$, then $\cI_{G,\Q}^r\ne0$.
\end{theorem}
\begin{proof}
If $G$ is a torus, this is proved in Proposition~\ref{prop:rational-torus-sharp}. Otherwise, consider the groups $T$ and $T_q$ given at the beginning of this subsection. Apply the same construction in Section~\ref{sec:torilowerbound} to the rank-$r$ torus $T/T_q$, which gives a finite rational $T/T_q$-spectrum $X$ and ghosts $\sigma_i\colon\Sigma X\to X$ with
\[
 c=\sigma_r\circ\sigma_{r-1}\circ\cdots
     \circ\sigma_1\ne0 .
\]
Note that since $X$ is the suspension spectrum of the product of spheres with free $T/T_q$-action, its geometric fixed points at any nontrivial subgroup are contractible. By Lemma~\ref{lem:rational-finite-transport}, $\Ind^G_T (\Phi^{T_q})^{-1}X$ is a finite rational $G$-spectrum and each
\[
 \Ind_T^G(\Phi^{T_q})^{-1}(\sigma_i)
 \colon\Sigma \Ind^G_T (\Phi^{T_q})^{-1}X\longrightarrow \Ind^G_T (\Phi^{T_q})^{-1}X
\]
is a ghost. Therefore, $\Ind^G_T (\Phi^{T_q})^{-1}(c)$ is a composite of $r$ ghosts, and is nonzero by faithfulness.
\end{proof}

\begin{proof}[Proof of Theorem~\ref{thm:intro-rational}]
    Combine Theorem~\ref{thm:rational-general-upper} and Theorem~\ref{thm:rational-general-lower}.
\end{proof}

\raggedbottom

\bibliographystyle{alpha}
\bibliography{ref}

@article{ArlettazHurewicz,
  author = {Arlettaz, Dominique},
  title = {The exponent of the homotopy groups of {Moore} spectra and the stable {Hurewicz} homomorphism},
  journal = {Canadian Journal of Mathematics},
  volume = {48},
  number = {3},
  year = {1996},
  pages = {483--495},
  doi = {10.4153/CJM-1996-024-3}
}

@article{BGH,
  author = {Barthel, Tobias and Greenlees, J. P. C. and Hausmann, Markus},
  title = {On the {Balmer} spectrum for compact {Lie} groups},
  journal = {Compositio Math.},
  volume = {156},
  number = {1},
  year = {2020},
  pages = {39--76},
  doi = {10.1112/S0010437X19007656}
}

@article{Bohmann,
  author = {Bohmann, Anna Marie},
  title = {The equivariant generating hypothesis},
  journal = {Algebr. Geom. Topol.},
  volume = {10},
  number = {2},
  year = {2010},
  pages = {1003--1016}
}

@article{CCM,
  author = {Chebolu, Sunil K. and Christensen, J. Daniel and Min{\'a}{\v{c}}, J{\'a}n},
  title = {Ghosts in modular representation theory},
  journal = {Adv. Math.},
  volume = {217},
  number = {6},
  year = {2008},
  pages = {2782--2799}
}

@article{Christensen,
  author = {Christensen, J. Daniel},
  title = {Ideals in triangulated categories: phantoms, ghosts and skeleta},
  journal = {Adv. Math.},
  volume = {136},
  number = {2},
  year = {1998},
  pages = {284--339}
}

@article{DressSolvable,
  author = {Dress, Andreas},
  title = {A characterisation of solvable groups},
  journal = {Math. Z.},
  volume = {110},
  number = {3},
  year = {1969},
  pages = {213--217}
}

@article{FauskSurvey,
  author = {Fausk, H.},
  title = {Survey on the {Burnside} ring of compact {Lie} groups},
  journal = {J. Lie Theory},
  volume = {18},
  year = {2008},
  pages = {351--368}
}

@article{FauskOliver,
  author = {Fausk, H. and Oliver, B.},
  title = {Continuity of {$\pi$}-perfection for compact {Lie} groups},
  journal = {Bull. London Math. Soc.},
  volume = {37},
  number = {1},
  year = {2005},
  pages = {135--140}
}

@incollection{Freyd,
  author = {Freyd, Peter},
  title = {Stable homotopy},
  booktitle = {Proceedings of the Conference on Categorical Algebra (La Jolla, Calif., 1965)},
  publisher = {Springer},
  address = {New York},
  year = {1966},
  pages = {121--172}
}

@article{GM,
  author = {Greenlees, J. P. C. and May, J. P.},
  title = {Generalized {Tate} cohomology},
  journal = {Mem. Amer. Math. Soc.},
  volume = {113},
  number = {543},
  year = {1995}
}

@article{GreenleesTriangulated,
  author  = {Greenlees, J. P. C.},
  title   = {Triangulated categories of rational equivariant
             cohomology theories},
  journal = {Oberwolfach Rep.},
  volume  = {3},
  number  = {1},
  year    = {2006},
  pages   = {480--488},
  doi     = {10.4171/OWR/2006/08}
}

@article{GreenleesShipleyFree,
  author = {Greenlees, J. P. C. and Shipley, B.},
  title = {An algebraic model for free rational {$G$}-spectra for connected compact {Lie} groups {$G$}},
  journal = {Math. Z.},
  volume = {269},
  number = {1--2},
  year = {2011},
  pages = {373--400},
  doi = {10.1007/s00209-010-0741-2}
}

@article{GreenleesTorusI,
  author = {Greenlees, J. P. C.},
  title = {Rational torus-equivariant stable homotopy {I}: calculating groups of stable maps},
  journal = {J. Pure Appl. Algebra},
  volume = {212},
  number = {1},
  year = {2008},
  pages = {72--98}
}

@article{GreenleesTorusII,
  author = {Greenlees, J. P. C.},
  title = {Rational torus-equivariant stable homotopy {II}: {Algebra} of the standard model},
  journal = {J. Pure Appl. Algebra},
  volume = {216},
  number = {10},
  year = {2012},
  pages = {2141--2158}
}

@article{GreenleesToralSupport,
  author = {Greenlees, J. P. C.},
  title = {Rational equivariant cohomology theories with toral support},
  journal = {Algebr. Geom. Topol.},
  volume = {16},
  number = {4},
  year = {2016},
  pages = {1953--2019}
}

@article{GreenleesBalmer,
  author = {Greenlees, J. P. C.},
  title = {The {Balmer} spectrum of rational equivariant cohomology theories},
  journal = {J. Pure Appl. Algebra},
  volume = {223},
  number = {7},
  year = {2019},
  pages = {2845--2871}
}

@unpublished{GreenleesFiniteWeylBlocks,
  author = {Greenlees, J. P. C.},
  title = {Rational {$G$}-spectra over blocks with finite {Weyl} groups},
  year = {2026},
  eprint = {2508.07752v2},
  archivePrefix = {arXiv},
  note = {Revised preprint, arXiv:2508.07752v2},
  url = {https://arxiv.org/abs/2508.07752v2}
}

@article{HedenlundRognes,
  author = {Hedenlund, Alice and Rognes, John},
  title = {A multiplicative {Tate} spectral sequence for compact {Lie} group actions},
  journal = {Mem. Amer. Math. Soc.},
  volume = {294},
  number = {1468},
  year = {2024}
}

@book{HHR,
  author = {Hill, Michael A. and Hopkins, Michael J. and Ravenel, Douglas C.},
  title = {Equivariant Stable Homotopy Theory and the {Kervaire} Invariant Problem},
  series = {New Mathematical Monographs},
  volume = {40},
  publisher = {Cambridge University Press},
  address = {Cambridge},
  year = {2021}
}

@article{Illman,
  author = {Illman, S.},
  title = {The equivariant triangulation theorem for actions of compact {Lie} groups},
  journal = {Math. Ann.},
  volume = {262},
  year = {1983},
  pages = {487--501}
}

@book{LMS,
  author = {Lewis, Jr., L. Gaunce and May, J. Peter and Steinberger, Mark},
  title = {Equivariant stable homotopy theory},
  series = {Lecture Notes in Mathematics},
  volume = {1213},
  publisher = {Springer-Verlag},
  address = {Berlin},
  year = {1986},
  note = {With contributions by J. E. McClure}
}

@article{MayWirth,
  author = {May, J. P.},
  title = {The {Wirthm{\"u}ller} isomorphism revisited},
  journal = {Theory Appl. Categ.},
  volume = {11},
  year = {2003},
  pages = {132--142}
}

@article{MM,
  author = {Mandell, Michael A. and May, J. Peter},
  title = {Equivariant orthogonal spectra and {$S$}-modules},
  journal = {Mem. Amer. Math. Soc.},
  volume = {159},
  number = {755},
  year = {2002}
}

@unpublished{MX,
  author = {Ma, Sihao and Xu, Zhouli},
  title = {Generating hypotheses along the motivic deformation},
  year = {2026},
  note = {arXiv: 2609.15253},
  archivePrefix = {arXiv},
  eprint = {2609.15253v1},
  primaryClass = {math.AT}
}

@unpublished{MSXZ,
  author = {Ma, Sihao and Shi, XiaoLin Danny and Xu, Zhouli and Zhang, Shangjie},
  title = {Equivariant generating hypotheses for finite groups},
  year = {2026},
  eprint = {2609.24390v2},
  archivePrefix = {arXiv},
  note = {arXiv:2609.24390v2},
  url = {https://arxiv.org/abs/2609.24390v2}
}

@article{Minami,
  author = {Minami, Haruo},
  title = {An alternative proof of some results on the framed bordism classes of low rank simple {Lie} groups},
  journal = {Math. J. Okayama Univ.},
  volume = {60},
  year = {2018},
  pages = {165--173},
  doi = {10.18926/mjou/56016}
}

@article{SchwedeShipleyModules,
  author = {Schwede, Stefan and Shipley, Brooke},
  title = {Stable model categories are categories of modules},
  journal = {Topology},
  volume = {42},
  number = {1},
  year = {2003},
  pages = {103--153},
  doi = {10.1016/S0040-9383(02)00006-X}
}

@article{SerreClasses,
  author = {Serre, Jean-Pierre},
  title = {Groupes d'homotopie et classes de groupes ab{\'e}liens},
  journal = {Ann. of Math. (2)},
  volume = {58},
  number = {2},
  year = {1953},
  pages = {258--294}
}

@book{Spanier,
  author = {Spanier, Edwin H.},
  title = {Algebraic Topology},
  publisher = {McGraw--Hill},
  address = {New York},
  year = {1966}
}

@article{WX,
  author = {Wang, Guozhen and Xu, Zhouli},
  title = {The triviality of the 61-stem in the stable homotopy groups of spheres},
  journal = {Ann. of Math. (2)},
  volume = {186},
  number = {2},
  year = {2017},
  pages = {501--580},
  mrnumber = {3702672}
}
\end{document}